\documentclass[onecolumn]{elsart}
\usepackage{amsmath,amssymb,amsfonts,bm}
\AtBeginDocument{%
   
  \newenvironment{proof}[1][Proof]%
    {\par\noindent\textit{#1.}\ \ignorespaces}%
    {\unskip\nobreak\hfill\rule{1.1ex}{1.1ex}\par}%
}

\makeatletter
\g@addto@macro\normalsize{%
  \setlength\abovedisplayskip{4pt plus 2pt minus 1pt}%
  \setlength\belowdisplayskip{4pt plus 2pt minus 1pt}%
  \setlength\abovedisplayshortskip{0pt plus 1pt}%
  \setlength\belowdisplayshortskip{2pt plus 1pt}}
\makeatother
\usepackage{graphicx}

\usepackage{textcomp}
\usepackage{xcolor}
\usepackage{color}          
\usepackage{graphics} 
\usepackage{epsfig}
\usepackage{times} 
\usepackage{textcomp}
\usepackage[numbers,square,sort&compress]{natbib}
\usepackage{algorithm}
\usepackage{algorithmicx}
\usepackage{algpseudocode}

\newenvironment{proof}{{ {\it{Proof.}}$\;$}}{\hfill$\blacksquare$}
\newtheorem{ass}{Assumption}
\theoremstyle{definition}

\usepackage[american]{circuitikz}
\usetikzlibrary{calc,positioning}
\usepackage{etoolbox}
\usepackage{float}
\usepackage{dsfont}
\usepackage{enumerate}

\usepackage{tikz}
\usetikzlibrary{arrows.meta,calc}
\colorlet{colon}{red!65!black}
\colorlet{healthy}{blue!35}
\colorlet{skin}{orange!25}
\newcommand{\bed}[3]{%
  \begin{scope}[shift={(#1,#2)}]
    \draw[gray!70, line width=0.6pt] (0.06,0) -- (0.06,0.12) (0.70,0) -- (0.70,0.12);
    \fill[gray!45] (0,0.12) rectangle (0.76,0.19);
    \fill[gray!60] (0,0.12) rectangle (0.055,0.43);
    \fill[white, draw=gray!50, line width=0.2pt] (0.17,0.235) ellipse (0.095 and 0.045);
    \fill[skin, draw=black!60, line width=0.3pt] (0.17,0.30) circle (0.07);
    \fill[#3, draw=black!50, line width=0.3pt, rounded corners=1.5pt] (0.25,0.19) rectangle (0.75,0.31);
  \end{scope}}
\newcommand{\person}[3]{%
  \begin{scope}[shift={(#1,#2)}]
    \fill[#3, draw=black!50, line width=0.3pt, rounded corners=2pt] (-0.09,0) rectangle (0.09,0.27);
    \fill[skin, draw=black!60, line width=0.3pt] (0,0.35) circle (0.07);
  \end{scope}}
\newcommand{\germ}[3]{%
  \begin{scope}[shift={(#1,#2)}]
    \foreach \a in {0,45,...,315}{
      \draw[green!45!black, line width=0.45pt] (\a:#3) -- (\a:1.55*#3);
      \fill[green!45!black] (\a:1.6*#3) circle (0.28*#3);}
    \fill[green!55!black!70!yellow, draw=green!40!black, line width=0.4pt] (0,0) circle (#3);
    \fill[green!30!black] (-0.3*#3,0.25*#3) circle (0.18*#3) (0.35*#3,-0.1*#3) circle (0.14*#3) (-0.05*#3,-0.4*#3) circle (0.12*#3);
  \end{scope}}
\begin{document}

\begin{frontmatter}
\title{$L_1$ Optimal Control of Positive Systems with Jump Diffusions\thanksref{footnoteinfo}} %

\thanks[footnoteinfo]{This work is supported by the Wallenberg AI, Autonomous Systems and Software Program (WASP), the Knut and Alice Wallenberg Foundation, the European Research Council under the  grant No 101199738, by the Swedish Research Council under the grant 2021-06316, 2024-00185, and by the Swedish Foundation for Strategic Research.}
\author[Lund]{Alba Gurpegui}\ead{alba.gurpegui\_ramon@control.lth.se},    %
\author[Aalborg]{Mohamad Al Ahdab}\ead{maah@es.aau.dk},               %
\author[Lund]{Anders Rantzer}\ead{anders.rantzer@control.lth.se}  %
\address[Lund]{Department of Automatic Control and the ELLIIT Strategic Research Area at Lund University, Lund, Sweden}  %
\address[Aalborg]{Section of Automation and Control, Department of Electronic Systems, Aalborg University, Aalborg, Denmark.}
\begin{abstract}
We present an $L_1$-optimal control problem class with linear nonnegative costs for positive systems driven by multiplicative Brownian noise and random discrete events, subject to elementwise linear input constraints. Each event increases the state by a nonnegative amount, and events occur at a rate that is affine in the state and the input, so that the controller acts on how often events happen. Forward invariance of the positive orthant is established for the resulting jump-diffusion dynamics. Both finite-horizon and long-run average infinite-horizon problems are considered. These problems admit explicit solutions, given by a switching linear state feedback, characterized by a vector-valued ordinary differential equation in the finite-horizon case and by an algebraic equation, solvable by linear programming, in the average-cost case. Notably, the value function and optimal policy depend on the events only through the average increase of the state that they cause per unit time, and coincide with those of the deterministic positive system describing the mean of the state. Examples on population harvesting and hospital infection control illustrate our results.
\end{abstract}

\end{frontmatter}

\section{Introduction}
Stochastic optimal control is a fundamental area of control theory, which studies how to control dynamical systems whose evolution is affected by random disturbances~\cite[]{aastrom2012introduction}. In continuous time, uncertainty is most often modeled by Brownian motion, which leads to Itô diffusions~\cite[]{oskendal}. A classical problem in this setting is the Linear Quadratic Gaussian (LQG) problem~\cite[]{kalman_lqg}, which minimizes a quadratic cost for linear systems with Gaussian noise and admits closed-form solutions. Brownian motion, however, describes uncertainty that accumulates continuously in time, and it cannot capture sudden changes of the state caused by discrete events. Such events are modeled by jump processes, in which the state changes abruptly at random times. Jump diffusions combine both sources of uncertainty, since the state follows a diffusion between events and jumps whenever an event occurs~\cite[]{book_oskendal_jumps,book_jump_diff}.

Diffusions, jump processes and jump diffusions arise in a wide range of applications. In this work, we consider Brownian noise that enters multiplicatively, as in geometric Brownian motion, which is the basis of the Black–Scholes model of asset prices~\cite[]{black1973pricing} and is also used to model populations in random environments~\cite[]{lande2003stochastic}. Jumps were added to this model in~\cite[]{merton1976option} to account for sudden price changes, and affine jump diffusions are now standard in finance to model interest rates and default risk~\cite[]{duffie2000transform,duffie2002affine}. Without diffusion, jump processes describe biochemical reaction networks~\cite[]{gillespie1977exact,anderson2015stochastic}, and the spread of pathogens within hospitals~\cite[]{pelupessy2002assess}. An important distinction among these models is how often the jumps occur. In the Lévy framework of~\cite[]{book_oskendal_jumps,cont2003financial}, the jumps are driven by a Poisson random measure with a fixed intensity, so that the state affects only their size. In many applications, however, the rate of events depends on the state, as for chemical reactions~\cite[]{gillespie1977exact}, colonizations of patients~\cite[]{pelupessy2002assess} or affine jump diffusions~\cite[]{duffie2000transform}. Such events are described by counting processes with stochastic intensities~\cite[]{bremaud_martingale}, or state-dependent Poisson processes~\cite[]{book_jump_diff}.

Optimal control of jump diffusions has been studied by dynamic programming, where the Hamilton–Jacobi–Bellman (HJB) equation contains an additional term that accounts for the change of the value function at each jump~\cite[]{book_jump_diff}, and by stochastic maximum principles~\cite[]{tang1994necessary,framstad2004sufficient}. Linear dynamics with quadratic costs lead to Riccati equations~\cite[]{hu2008partial}, which also arise in the optimal and $H_\infty$ control of linear stochastic reaction networks~\cite[]{briat2022continuous1,briat2022continuous2}, while the control of the rate of a jump process was considered in~\cite[]{boel1977optimal}. Beyond these cases, explicit solutions are rarely available. In this work, we are inspired by an optimal control problem class with linear costs, positive linear dynamics and elementwise linear constraints on the inputs, which we refer to as the Linear Regulator (LR) problem. The LR problem admits explicit solutions in discrete~\cite[]{li2024exact} and continuous time~\cite[]{TAC_LR}, given by equations whose number of unknowns grows linearly with the state dimension. Linear costs are also natural in applications, since the $L_1$-norm is often preferred over the $L_2$-norm when inputs are constrained or resources must be allocated sparsely~\cite[]{nagahara2023sparse}, for instance in minimum-fuel~\cite[]{ross2006space} and maximum hands-off control~\cite[]{nagahara2013maximum}.

A relevant feature of the LR framework is the positivity of the dynamics, which arises naturally in models of nonnegative quantities such as prices, populations or numbers of patients. In deterministic systems, forward invariance of the positive orthant follows from the Metzler structure of the state matrix~\cite[]{Luenberger,FarinaRinaldi2000}. In the presence of Brownian noise this is no longer sufficient, since the noise may push the state below zero even when the drift alone would keep it nonnegative. In~\cite[]{stochastic_LR}, forward invariance was established for multiplicative noise with diagonal diffusion matrices, since such noise vanishes whenever the corresponding component of the state is zero. With jumps, positivity additionally requires that every jump keeps the state in the orthant, which holds when jumps can only increase the state, as for births, admissions of patients or rainfall events. For affine processes, this is characterized by admissibility conditions on the jump measures~\cite[]{duffie2002affine}. In positive systems with Markov and semi-Markov jumps~\cite[]{zhang2014stochastic,zong2020,qi2018mathscr}, the jumps instead switch the system matrices rather than displacing the state.

\color{black} The main contributions of this paper are summarized as follows.
\begin{enumerate}[C1]
    \item  We introduce a stochastic framework for positive systems with two sources of uncertainty, namely multiplicative Brownian noise and random discrete events. Each event increases the state by a nonnegative, possibly random, amount, and events occur at a rate that is affine in the state and the input. The controller can therefore act on how often events occur, while a constant part of the rate accounts for spontaneous events that occur independently of both. 
    \item We establish the forward invariance of the positive orthant for every admissible input, and show that, although events become more frequent as the state grows, the moments of the state and the expected number of events remain finite. 
    \item In the finite-horizon setting, we show that the value function is affine in the state and that the optimal policy is a switching linear state feedback, both obtained from a vector-valued backward ODE. 
    \item In the infinite-horizon case, we consider the long-run average cost. We show that the optimal average cost does not depend on the initial state and is attained by a static linear state feedback. Both are obtained from an algebraic equation that can be solved by linear programming whenever the mean dynamics are stabilizable.
    \item We show that the value function and the optimal policy coincide with those of the deterministic positive system that describes the evolution of the mean of the state, and that they depend on the events only through the average increase of the state that they cause per unit time. 
    \item We illustrate the framework on population harvesting and hospital infection control, based on models from the literature.
\end{enumerate}
Compared with~\cite[]{stochastic_LR}, where the LR framework was formulated for positive systems with multiplicative Brownian noise, the framework in C1 adds random events whose rates depend on the state and the input. Hence, in contrast with~\cite[]{book_oskendal_jumps}, the control acts on how often jumps occur rather than on their size. Positivity in C2 follows from~\cite[]{stochastic_LR} between events, since jumps only increase the state. The moment bounds in C2, however, require new arguments, since the number of events grows with the state and the standard results for diffusions and jump diffusions do not apply. Spontaneous events make the value function in C3 affine rather than linear and make the undiscounted accumulated cost grow with the horizon. Since we are interested in the long-run performance of the system, C4 considers the long-run average cost %
with persistent process noise, instead of the discounted cost of~\cite[]{stochastic_LR}. The main difference lies in C5. Multiplicative Brownian noise leaves the mean of the state unchanged, so that in~\cite[]{stochastic_LR} the solution coincides with that of the problem without noise. Here, the events change the mean of the state, and the solution coincides with that of the deterministic system that describes this mean, which depends on the rates and sizes of the events.

\subsection{Notation}
Let $\mathds{R}_{+}$ denote the set of nonnegative real numbers. $X > Y$ $(X \geq Y)$ means all elements of the matrix $(X-Y)$ are positive (nonnegative).  A matrix $X$  is positive if its entries are nonnegative and at least one is nonzero. $\left | X \right |$ means elementwise absolute value. $\mathds E^{t,x}[\cdot]:=\mathds E[\cdot | x(t)=x]$ is the conditional expectation, $\mathds E^{x}[\cdot]:=\mathds E[\cdot\,|\,x(0)=x]$ and $\mathds P^{t,x}$ the corresponding probability. A square matrix is Metzler if its off-diagonal entries are nonnegative, and Hurwitz if all its eigenvalues have negative real part. $\mathds 1$ denotes the vector of ones. For $a,b\in\mathds R$, $a\wedge b=\min\{a,b\}$. For a set $\mathcal Q \subset \mathcal A \times \mathcal B$, $C^{1,2}(\mathcal Q)$ is the class of functions that are continuously differentiable in $\mathcal A$ and twice continuously differentiable in $\mathcal B$. The signum of a scalar, $\mathrm{sign}(x)$, equals $\big\{-1\big\}$ if $x<0$, $[-1, 1]$ if $x=0$ and $\big\{+1\big\}$ if $x>0$. 
\section{Stochastic Positive Systems}\label{Sec_stoch_pos_sys}
This section introduces the class of stochastic positive systems considered in this paper. We first introduce the Brownian motion and then counting processes whose rate depends on the state and on the input{, possibly with an additional constant component}. These two sources of uncertainty define the controlled jump diffusion~\eqref{sys_dyn}. We then state the assumptions under which the state remains nonnegative, and a moment bound which ensures that the stochastic integrals in~\eqref{sys_dyn2} have zero expectation, as needed in the proofs of Sections~\ref{sec_fin_hor} and~\ref{sec_avg}.

\subsection{Brownian motion}
In what follows, all random processes are defined on a probability space $(\Omega,\mathcal F,\mathds P)$~\cite[]{oskendal}. Let $\mathcal F_t\subset\mathcal F$ be a nondecreasing family of sigma algebras, representing the information available up to time $t$. Let $w(t)=(w_1(t),\dots,w_{n_w}(t))\in\mathds R^{n_w}$, $t\ge0$, $w(0)=0$, be a Brownian motion adapted to $\mathcal F_t$ and satisfying
$$\mathds E\big[(w(t)-w(s))(w(t)-w(s))^\top\big]=(t-s)I_{n_w}$$
for all $0\le s\le t$. Hence $w_1,\dots,w_{n_w}$ are independent standard Brownian motions, and stochastic integrals with respect to $w$ of square-integrable integrands have zero expectation~\cite[Thm. 3.2.1]{oskendal}.

\subsection{Event-counting processes}
\color{black} To model the discrete events, we use counting processes whose rate depends on the current state and input. Let $n_p$ be the number of event types, let $P_j(t)$ be the number of events of type $j$ in $[0,t]$, and let $P(t)=(P_1(t),\dots,P_{n_p}(t))$. Each $P_j$ starts at $P_j(0)=0$, is piecewise constant and right continuous, is adapted to $\mathcal F_t$, and increases by one at each event of type $j$. The events occur at a state and input dependent rate $\lambda_j(x,u)$, in the sense that
\begin{align}\label{cond_mean}
    \mathds E[dP_j(t) \hspace{1mm} | \hspace{1mm} x(t)=x, \hspace{1mm} u(t)=u]=\lambda_j(x,u)dt
\end{align}
for $j=1,\dots n_p$, where the rates are {affine}
\begin{align}\label{event_rates}
    \lambda(x,u)={\mu\, +}\, Mx+Lu, 
\end{align}
with $\mu\in\mathds R^{n_p}_+$, $M\in \mathds R^{n_p \times n}$, and $L \in \mathds R^{n_p\times m}$. The constant $\mu$ accounts for events whose rate does not depend on the state or the input, such as meals or imported infections. We refer to them as spontaneous events. The case $\mu=0$, in which every event is triggered by the state or the input, is allowed. If $\lambda$ is constant, $P_j$ is a simple Poisson process~\cite[Prop. 1.11]{book_jump_diff}, hence its increments are independent and $P_j(t)$ is Poisson distributed with mean $\lambda_j t$. With state dependent rates this is no longer true, and $P_j$ is a state dependent Poisson process in the sense of~\cite[Sec. 5.2.2]{book_jump_diff}. The compensated process of $P_j$ obtained by subtracting from the number of events its accumulated rate, $\tilde P_j(t)=P_j(t)-\int_0^t\lambda_j(x(s),u(s))\,ds$. In differential form, this splits each increment into its mean and a zero-mean part,
\begin{align}\label{lambda}
dP_j(t)=\lambda_j\big(x(t),u(t)\big)dt+d\tilde P_j(t).
\end{align}
By~\eqref{cond_mean}, $\mathds E[d\tilde P_j(t)\mid x(t),u(t)]$$=0$. Moreover, $\int_0^tg(s)\,d\tilde P_j(s)$ has zero expectation for every process $g$ determined by the information before $s$ with $\mathds E\int_0^t|g(s)|\lambda_j(x(s),$ $u(s))\,ds<\infty$ \cite[Ch. III, T8]{bremaud_martingale}. Hence, as for the Itô integral with respect to $w$, stochastic integrals with respect to $\tilde P_j$ have zero expectation under this integrability condition. In particular, $\tilde P_j$ is a martingale if it is integrable, that is, if $\mathds E\int_0^t\lambda_j\,ds<\infty$, which means that the expected number of events in $[0,t]$ is finite.

In~\cite[Ch. 1 and 3]{book_oskendal_jumps}, the jumps are driven by a Poisson random measure whose Lévy measure is fixed in advance, so the state and the control affect only the size of the jumps and not how often they occur. In our model it is the opposite, since the size $F_j$ is constant and the rate $\lambda_j(x,u)$ depends on the state and the control. Existence of solutions is therefore obtained by construction, see Lemma~\ref{lem_moments} $(ii)$.
\subsection{Positive Systems Driven by Jump Diffusions}
In this work we consider
\begin{align}\label{sys_dyn}
    dx(t)&=(Ax(t)+Bu(t))dt+\sum_{k=1}^{n_w}D_k x(t) dw_k(t)\\
    &~~~~~~~~~~~~~~~~+\sum_{j=1}^{n_p}F_j dP_j(t), \hspace{1mm} x(0)=x_0\in \mathds R^n_+\notag
\end{align}
on $0\leq t\leq T$, where $x(t)\in\mathds R^n$, $u(t)\in\mathds R^m$, $A,D_k\in\mathds R^{n\times n}$, $B\in\mathds R^{n\times m}$, $F_j\in\mathds R^n$, $w$ is the Brownian motion introduced above and $P$ is as in~\eqref{cond_mean}, ~\eqref{event_rates}. Between events, $x$ follows the diffusion of~\cite[]{stochastic_LR}. At an event time $T_\nu$, the state jumps from its value just before the event, $x(T_\nu^-)=\lim_{t\uparrow T_\nu}x(t)$, according to
\begin{align}\label{state_jump}
    x(T_\nu)=x(T_\nu^-)+ \sum_jF_j\Delta P_j(T_\nu),
\end{align}
where $\Delta P_j(T_\nu)=P_j(T_\nu)-P_j(T_\nu^-)$ is one if an event of type $j$ occurs at $T_\nu$ and zero otherwise. Since~\eqref{cond_mean} only specifies the rate of each type, events of different types may occur at the same time, in which case their jumps add up. We write $F=[F_1\ \cdots\ F_{n_p}]\in\mathds R^{n\times n_p}$, so that $\sum_jF_j\,dP_j=F\,dP$. The input is state scaled and bounded such that
\begin{align}\label{input_bound}
    |u(t)|\leq Ex(t), \hspace{2mm} E \in \mathds R_+^{m \times n}.
\end{align}
Substituting~\eqref{lambda} into~\eqref{sys_dyn} gives
\begin{align}\label{sys_dyn2}
  dx(t)&=(\hat Ax(t)+\hat Bu(t){+F\mu})dt\\
  &~~~~~~~~+ \sum_k D_k x(t)dw_k(t)+ Fd\tilde P(t)\notag 
\end{align}
with $\hat A= A+FM$, $\hat B=B+FL$. In~\eqref{sys_dyn2} both noise terms have zero mean, and the mean effect of the jumps, $F\lambda(x,u){=F\mu+FMx+FLu}$, has been absorbed into the matrices $\hat A$ and $\hat B$ {and the constant term $F\mu$}. Observe that the model of~\cite[]{stochastic_LR} is recovered with $F=0$, $B=[B_1, \dots, B_{M'}]$ and $E=[e_1 I, \dots, e_{M'}I]^{\top}$. Then $|B|E=\sum_{m'}e_{m'}|B_{m'}|$.
\begin{ass}\label{ass_1}
The system~\eqref{sys_dyn} with rates~\eqref{event_rates} and input bound~\eqref{input_bound} satisfies the following.
    \begin{enumerate}[(i)]
        \item Each $D_k$ is diagonal, for $k=1,\dots, n_w$.
        \item $A-|B|E$ is Metzler.
        \item $F\geq 0$, i.e. the jumps are nonnegative.
        \item $M-|L|E \geq 0$.
    \end{enumerate}
\end{ass}
\begin{rem}
    Conditions $(i)$ and $(ii)$ are those of~\cite[]{stochastic_LR} and give positivity of the continuous part. Condition $(iii)$ {ensures that jumps can only increase the state, so they cannot take it outside the nonnegative orthant}. Lastly, condition $(iv)$ {guarantees that the rates are nonnegative, since $\lambda(x,u)\geq\mu+(M-|L|E)x\geq 0$} whenever $x\geq 0$ and $|u|\leq Ex$.
\end{rem}
\begin{rem}
    Suppose events of type $j$ had a general size $h_j(x,u)$. For {an affine} value function $V(x)=p^\top x{\, +\, c}$, the expected change due to jumps in time $dt$ is
    \begin{align*}
        \scalebox{.9}{$\sum_j\lambda_j(x,u)\big[V(x+h_j)-V(x)\big]dt=\sum_j\lambda_j(x,u)\,p^\top h_j(x,u)\,dt.$}
    \end{align*}
    The explicit LR solutions~\cite[]{stochastic_LR,TAC_LR} need this term to be {affine} in $(x,u)$. If both $\lambda_j$ and $h_j$ depend linearly on $(x,u)$, the product is quadratic. For example, $\lambda_j=m_j^\top x$ and $h_j=H_jx$ give $(m_j^\top x)(p^\top H_jx)$, and {an affine} $V$ can no longer solve the HJB equation. Hence only one of the two factors may depend on $(x,u)$. We choose constant sizes $h_j=F_j$ and {affine} rates~\eqref{event_rates} so that the control acts on how often events occur. %
\end{rem}
The next lemma shows that the matrices $\hat A$ and $\hat B$ of~\eqref{sys_dyn2} inherit the structure of Assumption~\ref{ass_1}.
\begin{lem}\label{lem_metzler}
    Under Assumption~\ref{ass_1}, $\hat A-|\hat B|E$ is Metzler.
\end{lem}
\begin{proof}
    Since $F,E\ge0$, $|B+FL|E\le|B|E+F|L|E$. Hence
    \begin{align*}
        \hat A-|\hat B|E\ge(A-|B|E)+F(M-|L|E)
    \end{align*}
    which is Metzler by Assumption~\ref{ass_1} $(ii)$ to $(iv)$.
\end{proof}

The class of admissible control policies $\mathcal U(x(\cdot))$ is defined by
\begin{align*}
    \mathcal U(x(\cdot))=\big\{u(\cdot):\ |u(t)|\le Ex(t),\ \forall t\big\},
\end{align*}
where $u(t)$ depends only on the information available up to time $t$, and $u(\cdot)$ is such that~\eqref{sys_dyn} has a unique solution with finitely many events on every bounded time interval.

The next theorem shows that, under Assumption~\ref{ass_1}, the state remains nonnegative for every admissible input. This property is what allows an affine value function in Sections~\ref{sec_fin_hor} and~\ref{sec_avg}.
\begin{thm}\label{thm_pos}
    Let Assumption~\ref{ass_1} hold, $x_0\in\mathds R^n_+$ and $u\in\mathcal U(x(\cdot))$. Then $x(t)\in\mathds R^n_+$ for all $t\in[0,T]$, almost surely.
\end{thm}
\begin{proof}
    Let $0=T_0<T_1<\dots <T_N$ be the times in $[0,T]$ at which events occur, of which there are finitely many almost surely. Set $T_{N+1}=T$, and note that almost surely no event occurs exactly at $T$. We first show by induction that $x(T_\nu)\ge0$ for $\nu=0,\dots,N$. For $\nu=0$, $x(T_0)=x_0\ge0$. Now let $\nu<N$ and assume $x(T_\nu)\ge0$. 
    
    On $[T_\nu,T_{\nu+1})$ no events occur, and $x$ solves $dx=(Ax+Bu)\,dt+\sum_k D_kx\,dw_k$, which is the system of~\cite[]{stochastic_LR}. %
    Any $u$ with $|u|\le Ex$ can be written as $u=K(t)x$ with $K(t)=\mathrm{diag}(\sigma(t))E$, where $\sigma_j(t)=u_j(t)/(E_jx(t))\in[-1,1]$ if $E_jx(t)>0$ and $\sigma_j(t)=0$ otherwise. Since $|K(t)|\le E$, and hence $|BK(t)|\le|B|E$, the off-diagonal entries of $A+BK(t)$ are bounded below by those of $A-|B|E$, which are nonnegative by $(ii)$ in Assumption~\ref{ass_1}. The proof of~\cite[Thm. 2]{stochastic_LR} is pathwise and only uses this property of the drift, so it applies with $\sum_m B_mK_m(t)$ replaced by $BK(t)$, from the starting point $x(T_\nu)$. Hence $x(T_\nu)\ge0$ implies $x(t)\ge0$ on $[T_\nu,T_{\nu+1})$ and, since $x$ is continuous on this interval and $\mathds R^n_+$ is closed, $x(T_{\nu+1}^-)\ge0$. Events of one or more types occur at $T_{\nu+1}$, so by~\eqref{state_jump} and $(iii)$ in Assumption~\ref{ass_1}, $x(T_{\nu+1})=x(T_{\nu+1}^-)+$ $\sum_jF_j\Delta P_j(T_{\nu+1})$ $\ge0$. This completes the induction.
    
    For $\nu=N$, the same argument gives $x(t)\ge0$ on $[T_N,T)$. Moreover $x(T)=x(T^-)\ge0$, since no event occurs at $T$. The intervals $[T_\nu,T_{\nu+1})$, $\nu=0,\dots,N$, together with $t=T$, cover $[0,T]$. Hence $x(t)\in\mathds R^n_+$ for all $t\in[0,T]$ on every sample path outside a set of probability zero, which proves the claim.
\end{proof}

A simulation scheme that preserves the positive orthant for every step size is given in Appendix~\ref{app_sim}.

The proofs in Sections~\ref{sec_fin_hor} and~\ref{sec_avg} take expectations in~\eqref{sys_dyn2} and use that the stochastic integrals have zero expectation. In~\cite[]{stochastic_LR}, the stochastic integral has zero expectation because~\cite[Thm. 5.2.1]{oskendal} guarantees $\mathds E\int_t^T\|x(\tau)\|^2d\tau<\infty$ for diffusions driven by Brownian motion. This result does not cover the jump term in~\eqref{sys_dyn}, and its counterpart for jump diffusions~\cite[Thm. 1.19]{book_oskendal_jumps} does not apply, since it is stated for jumps whose frequency does not depend on the state. Applying~\cite[Thm. 5.2.1]{oskendal} between events is not enough either, because the number of events is random and increases with the state. The next lemma provides the required integrability.

\begin{lem}\label{lem_moments}
Let Assumption~\ref{ass_1} hold and $(t,x)\in[0,T]\times\mathds R^n_+$. Then the following hold:
\begin{enumerate}[(i)]
    \item For every $u\in\mathcal U(x(\cdot))$ with $x(t)=x$,
    $$\sup_{\tau\in[t,T]}\mathds E_{t,x}\| x(\tau)\|^2<\infty,$$ and the expected number of events in $[t,T]$ is finite. Consequently, for every bounded deterministic $\psi$, the stochastic integrals $\int_t^T\psi^\top D_kx\,dw_k$ and $\int_t^T\psi^\top F\,d\tilde P$ have zero expectation.
    \item Any linear feedback $u=K(\tau)x$ with $K(\tau)$ deterministic, bounded, measurable and $|K(\tau)|\le E$ is admissible, that is, $u\in\mathcal U(x(\cdot))$.
\end{enumerate}
\end{lem}
\begin{proof}
$(i)$ Let $S(\tau)=\mathds 1^\top x(\tau)$, where $\tau\in[t,T]$ denotes the running time. By Theorem~\ref{thm_pos}, $S\ge0$ and $\|x(\tau)\|\le S(\tau)$, so it suffices to bound the first two moments of $S$. Since $x\ge0$, $|u|\le Ex$ and $F\ge0$, the drift in~\eqref{sys_dyn2} satisfies $\mathds 1^\top(\hat Ax+\hat Bu+F\mu)\le c_1S+\mathds 1^\top F\mu$, with $c_1=\max\{0,\max_i(\mathds 1^\top\bar A)_i\}$ and $\bar A=\hat A+|\hat B|E$. For $R>0$, let $\theta_R=\inf\{\tau\ge t:S(\tau)\ge R\}$ be the first time $S$ reaches $R$. Up to $\theta_R$ the state and the rates are bounded, so only finitely many events occur before $\theta_R$, and the stochastic integrals in~\eqref{sys_dyn2} stopped at $\theta_R$ have zero expectation. Grönwall's inequality~\cite[Lemma A.1]{khalil} gives $\mathds E^{t,x}[S(\tau\wedge\theta_R)]\le C_\tau:=(\mathds 1^\top x+\mathds 1^\top F\mu\,(\tau-t))e^{c_1(\tau-t)}$ for every $R$. Since jumps only increase $S$, $S(\theta_R)\ge R$, so $R\,\mathds{P}^{t,x}(\theta_R\le\tau)\le C_\tau$. Hence, almost surely, $\theta_R>\tau$ for $R$ large enough, so $S(\tau\wedge\theta_R)\to S(\tau)$, and Fatou's lemma gives $\mathds E^{t,x}[S(\tau)]\le C_\tau$. Since $\lambda_j\le\mu_j+c_2S$ with $c_2=\max_{j,i}(M+|L|E)_{ji}$, this gives $\mathds E^{t,x}\int_t^T\lambda_j\,d\tau\le\int_t^T(\mu_j+c_2C_\tau)\,d\tau<\infty$. Hence the expected number of events in $[t,T]$ is finite, and $\int_t^T\psi^\top F_j\,d\tilde P_j$ has zero expectation~\cite[Ch. III, T8]{bremaud_martingale}.
The same argument, with the same $\theta_R$, applies to $S^2$. Between events, the Itô formula~\cite[Thm. 4.2.1]{oskendal} bounds its drift by $c_3S^2$ for some constant $c_3\ge0$.  At an event time, $S$ increases by $\sum_j\phi_j\Delta P_j$, with $\phi_j=\mathbb 1^\top F_j$, so $S^2$ increases by $2S\sum_j\phi_j\Delta P_j+(\sum_j\phi_j\Delta P_j)^2\le\sum_j(2S\phi_j+n_p\phi_j^2)\Delta P_j$, where the cross terms are bounded by the Cauchy–Schwarz inequality and $\Delta P_j\in\{0,1\}$. Each event of type $j$ thus increases $S^2$ by at most $2S\phi_j+n_p\phi_j^2$, and such events occur at rate $\lambda_j\le\mu_j+c_2S$. Using $\mathds E^{t,x}[S(\tau\wedge\theta_R)]\le C_\tau$ for the terms that are linear in $S$, Grönwall's inequality and Fatou's lemma then give $\sup_{\tau\in[t,T]}\mathds E^{t,x}[S(\tau)^2]<\infty$, so $\int_t^T\psi^\top D_kx\,dw_k$ has zero expectation~\cite[Thm. 3.2.1]{oskendal}.

For $(ii)$, let $T_1<T_2<\dots$ be the times at which events occur and $T_\infty=\lim_\nu T_\nu$. Between events, $x$ solves the linear SDE $dx=(A+BK)x\,dt+\sum_kD_kx\,dw_k$, which has a unique strong solution~\cite[Thm. 5.2.1]{oskendal}, and at each event time the state jumps according to~\eqref{state_jump}. This defines a unique solution on $[t,T_\infty)$, which is nonnegative as in the proof of Theorem 4. If $T_\infty\le T$, then $S$ is unbounded on $[t,T_\infty)$, since otherwise the rates would be bounded and only finitely many events would occur, so $\theta_R<T_\infty$ for every $R$. The argument for (i) only uses $x$ on $[t,\theta_R\wedge T]$, so it gives $\mathds P_{t,x}(T_\infty\le T)\le\mathds P_{t,x}(\theta_R\le T)\le C_T/R$ for every $R$. Hence $T_\infty>T$ almost surely, and $u\in\mathcal U(x(\cdot))$.
\end{proof}

The following example illustrates why condition $(iii)$ in Assumption~\ref{ass_1} is needed, and how state dependent rates change the mean of the state, in contrast with multiplicative Brownian noise.
\begin{figure*}
    \centering
    \includegraphics[scale=0.27]{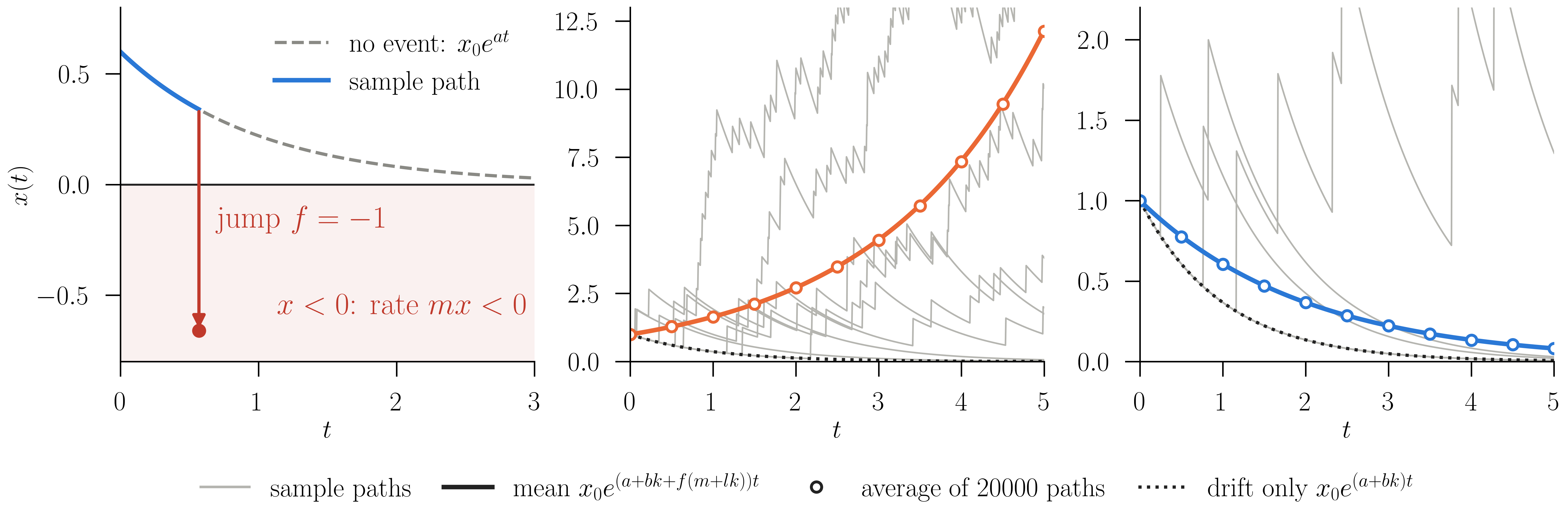}
    \caption{Figure illustrating Example~\ref{exmp_scalar}. Left: with $f<0$, the first event takes the state out of the nonnegative orthant. Middle: without control, $k=0$, events make the mean grow although the drift is stable. Right: reducing the event rate, $k=-1$, makes the mean decay.} %
    \label{exmp1}
\end{figure*}
\begin{exmp}\label{exmp_scalar}
    Consider the scalar system
    \begin{align*}
        dx&=(ax+bu)\,dt+f\,dP,\\ \lambda(x,u)&=mx+lu,\hspace{1mm} |u|\le ex.
    \end{align*}
\begin{enumerate}
    \item Let $f<0$, $m>0$, $a<0$, $u=0$, and $0<x_0<|f|$. Before the first event, $x(t)=x_0e^{at}<|f|$, and an event occurs with probability $1-e^{-mx_0/|a|}>0$. The state then jumps below zero, and the rate $mx$ becomes negative. Condition $(iii)$ is therefore essential.
    \item Let $f\ge0$, $m\ge|l|e$ and $u=kx$ with $|k|\le e$. Taking expectations in~\eqref{sys_dyn2} and using Lemma~\ref{lem_moments} gives $\mathds E[x(t)]=x_0e^{(a+bk+f(m+lk))t}$. In contrast, multiplicative Brownian noise leaves the mean unchanged~\cite[Ex. IV.1]{stochastic_LR}. Here each event raises $x$, which raises the rate of future events.%
\end{enumerate}
For $a=-1$, $b=0$, $f=1$, $m=1.5$, $l=1$, and $e=1$, note that with $k=0$, $\mathds E[x]=x_0e^{0.5t}$ grows even though the drift is stable, while with $k=-1$, the event rate is reduced and $\mathds E[x]=x_0e^{-0.5t}$ decays. The control acts only through the event rate. For instance, $x$ could be infection prevalence, events are outbreaks triggered by infected individuals, and $u$ an intervention that reduces their frequency. Both parts of the example are illustrated in Fig.~\ref{exmp1}.
\end{exmp}
\section{Finite-Horizon $L_1$ Optimal Control Problem}\label{sec_fin_hor}
\color{black} In this section we formulate the finite-horizon $L_1$ optimal control problem for~\eqref{sys_dyn}. The value function turns out to be {affine} in the state and the optimal policy is a switching state feedback, both obtained from a backward ODE. Compared with multiplicative Brownian noise, the ODE now contains the mean effect of the events through the matrices $\hat A$ and $\hat B${, while the spontaneous events add a term to the value function that does not depend on the state}. Define the set of all admissible time state pairs as $\mathcal Q=[0,T]\times\mathds R^n_+$. We are concerned with the following stochastic optimal control problem with zero terminal cost
\begin{align}\label{opt_prob}
    &\min_{u\in\mathcal U(x(\cdot))}\ \mathds E\Big[\int_0^T\big(s^\top x(t)+r^\top u(t)\big)dt\Big] \notag\\
    &~~~\text{Subject to}~\eqref{sys_dyn}, \hspace{1mm} x_0\in \mathds R^n_+,\hspace{1mm} u \in \mathcal U(x(\cdot)),
\end{align}
with $s\in\mathds R^n$ and $r\in\mathds R^m$. We propose a dynamic programming approach to characterize the optimal control policy. For each $(t,x)\in\mathcal Q$ and $u\in\mathcal U(x(\cdot))$, define the cost to go function by
\begin{align}\label{cost-to-go}
    C(t,x,u):=\mathds E^{t,x}\Big[\int_t^T\big(s^\top x(\tau)+r^\top u(\tau)\big)d\tau\Big],
\end{align}
and the value function $J:\mathcal Q\to\mathds R_+$ by
\begin{align}\label{value_functiom}
    J(t,x)=\inf_{u\in\mathcal U(x(\cdot))}C(t,x,u).
\end{align}

The next theorem is the main result of this section. It extends~\cite[Thm. 3]{stochastic_LR} to the jump diffusion~\eqref{sys_dyn} and characterizes the optimal control policy in terms of the stochastic HJB equation.
\begin{thm}\label{thm_finite}
    Let the matrices $A, D_k\in \mathbb R^{n \times n}$, $B\in \mathbb R^{n \times m}$, $F_j \in \mathbb R^n$, with $k=1,\dots n_w$, $j=1, \dots n_p$ satisfy the conditions in Assumption~\ref{ass_1} and consider $s\in\mathds R^n$, $r\in\mathds R^m$, $\hat A= A+FM$, and $\hat B=B+FL$. Suppose that 
    \begin{align}\label{nonneg_ass}
        s> E^\top|r|. 
    \end{align}
    Let $p(t)\in\mathds R^n_+$, $t\in[0,T]$, be the unique solution to the backward ODE
    \begin{align}\label{ODE_jump}
        -\dot p^\top(t)&=s^\top+p^\top(t) \hat A-\big|r^\top+p^\top(t) \hat B\big|E,\notag\\
        p(T)&=0.
    \end{align}
Then the following hold:
\begin{enumerate}[(i)]
    \item $J(t,x)=p^\top(t)x{\, +\, c(t)}$, {with $c(t)=\int_t^Tp^\top(\tau)F\mu\,d\tau$,} is the value function for the optimal control problem~\eqref{opt_prob}.
    \item Any optimal control is given by $u^*(t)=-K(t)x(t)$, where $K(t)$ satisfies
    \begin{align}\label{K(t)}
    \scalebox{.94}{$K(t)\in\mathrm{diag}\big(\mathrm{sign}(r+\hat B^\top p(t))\big)E$ }
    \end{align}
    for almost every $t\in[0,T]$.
\end{enumerate}
\end{thm}
\begin{rem}
    {The term $c(t)$ is the expected cost caused by spontaneous events in $[t,T]$, since events of type $j$ occur at rate $\mu_j$ and each one adds $p^\top(\tau)F_j$ to the cost to go. Since $c$ depends neither on $x$ nor on $u$, it does not affect the optimal policy~\eqref{K(t)}. If $\mu=0$, the value function is linear.}
\end{rem}
\begin{rem}
    Condition~\eqref{nonneg_ass} ensures that the running cost is nonnegative, since $s^\top x+r^\top u\ge(s-E^\top|r|)^\top x\ge0$ whenever $x\ge0$ and $|u|\le Ex$.
\end{rem}
\begin{rem}
    At indices $j$ where $\big(r+\hat B^\top p(t)\big)_j=0$, the right-hand side of~\eqref{K(t)} is set-valued, and the $j$th row of $K(t)$ can be any $\sigma_jE_j$ with $\sigma_j\in[-1,1]$, where $E_j$ denotes the $j$th row of $E$. On such singular arcs, the Hamiltonian is affine in $u$, since the running cost is linear and thus not strictly convex in the control. Hence the first-order optimality conditions do not determine the optimal control uniquely. All choices nevertheless give the same $p(t)$, because~\eqref{ODE_jump} depends on $r+\hat B^\top p(t)$ only through its absolute value.
\end{rem}
\begin{rem}
    The ODE~\eqref{ODE_jump} coincides with that of the deterministic LR problem~\cite[]{TAC_LR} for $\dot x=\hat Ax+\hat Bu$, $|u|\le Ex$. As for multiplicative Brownian noise, the value function and the optimal policy do not depend on $D_k$. They do not depend on the zero-mean part $F\,d\tilde P$ of the jumps either, but only on their mean effect $F\lambda(x,u)$, that is, on $FM$ and $FL${, and, through $c(t)$, on $F\mu$}.
\end{rem}
\begin{rem}
    In some applications, $s^\top x$ represents a reward for holding the state $x$ (e.g., capital in the allocation example of~\cite[Sec. V]{stochastic_LR}) and $r^\top u$ the cost of acting. The problem is then
    \begin{align}\label{max_prob}
        &\max_{u\in\mathcal U(x(\cdot))}\ \mathds E\Big[\int_0^T\big(s^\top x(t)-r^\top u(t)\big)dt\Big]\\        &~~~\mathrm{Subject}\hspace{1mm}\mathrm{ to}~\eqref{sys_dyn}, \hspace{1mm} x_0\in \mathds R^n_+,\hspace{1mm} u \in \mathcal U(x(\cdot)).\notag
    \end{align}
    Suppose that $s>-E^\top|r|$. Then, the value function remains $J(t,x)=p(t)^\top x{\, +\, c(t)}$, {with $c(t)=\int_t^Tp^\top(\tau)F\mu\,d\tau$,} where $p(t)$ satisfies
    \begin{align*}%
        \scalebox{.97}{$-\dot p^\top(t)=s^\top+p^\top(t)\hat A+\big|-r^\top+p^\top(t)\hat B\big|E, \quad p(T)=0,$}
    \end{align*}
and an optimal control is $u^*=K(t)x$ with $K(t)\in\mathrm{diag}(\mathrm{sign}(-r+\hat B^\top p))E$.
\end{rem}

Next we prove Theorem~\ref{thm_finite}.

\begin{proof}
    The right-hand side of~\eqref{ODE_jump} is globally Lipschitz in $p$, so by the theorem of Picard and Lindelöf~\cite[]{PicardLind}, it admits a unique solution $p:[0,T]\rightarrow \mathds R_+^n$. Nonnegativity of $p(t)$ follows from the monotone-systems argument of~\cite[Lem. 2]{TAC_LR} since $\hat A-|\hat B|E$ is Metzler by Lemma~\ref{lem_metzler} and $s-E^\top|r|>0$ by~\eqref{nonneg_ass}.
    
    Define $J(t,x)=p(t)^\top x{\, +\, c(t)}$. Since $J\in C^{1,2}(\mathcal Q)$, the verification theorem~\cite[Ch. III, Thm. 8.1]{viscosity_fleming} applies, where Dynkin's formula~\cite[Ch. III]{viscosity_fleming} holds for $J$ by Lemma~\ref{lem_moments}%
    \begin{align*}
        \scalebox{.97}{$\mathds E^{t,x}[J(T,x(T))]-J(t,x)=\mathds E^{t,x}\Big[\int_t^T\mathcal A^u J(\tau,x(\tau))\,d\tau\Big],$}
    \end{align*}
    where the backward evolution operator $\mathcal A^u$ applied to $J$ is
    \begin{align}
        \mathcal A^uJ&=\partial_{\tau} J+(Ax+Bu)^\top\partial_xJ\\
        &~~~~~~~~+\frac12\sum_{k=1}^{n_w}\mathrm{Tr}\big(D_kxx^\top D_k^\top\partial_x^2J\big)\notag\\
        &~~~~~~~~~~~~~~+\sum_{j=1}^{n_p}\lambda_j(x,u)\big[J(\tau,x+F_j)-J(\tau,x)\big].\notag
    \end{align}
{Here $\lambda(x,u)=\mu+Mx+Lu$.} Substituting {$J$}, the second-order term vanishes ($\partial_x^2J=0$) and each jump term becomes $\lambda_j(x,u)\,p^\top F_j$, so the last sum equals $p^\top F({\mu+}Mx+Lu)$. Since $J$ is affine in $x$, this also holds when events of different types occur at the same time, as the jump of $J$ at an event time is then $p^\top\sum_jF_j\Delta P_j$. Moreover, the stochastic integrals have zero expectation by Lemma~\ref{lem_moments}. Hence $\mathcal A^uJ=\dot p^\top x+\dot c+p^\top(\hat Ax+\hat Bu)+p^\top F\mu=\dot p^\top x+p^\top(\hat Ax+\hat Bu)$, since $\dot c=-p^\top F\mu$. Since $p(T)=0$ {and $c(T)=0$}, this gives
\begin{align}\label{J_proof}
    J(t,x)&=-\mathds E^{t,x}\Big[\int_t^T\Big[\dot p(\tau)^\top x(\tau)\\
    &~~~~~~~~~~~~~~~~~~+p(\tau)^\top\big(\hat Ax(\tau)+\hat Bu(\tau)\big)\Big]d\tau\Big].\notag
\end{align}
Observe that, for $x\in\mathds R^n_+$, the right-hand side of the ODE~\eqref{ODE_jump} can be expressed as
\begin{align*}
    -\dot p^\top x=\min_{|u|\le Ex}\Big\{s^\top x+r^\top u+p^\top\big(\hat Ax+\hat Bu\big)\Big\}.
\end{align*}
Since $x(\tau)\in\mathds R^n_+$ by Theorem~\ref{thm_pos}, for an arbitrary $u\in\mathcal U(x(\cdot))$ we have
\begin{align}\label{ineq_proof}
    -\dot p^\top x\le s^\top x+r^\top u+p^\top\big(\hat Ax+\hat Bu\big),
\end{align}
where equality holds if and only if
\begin{align*}
    \alpha(t)^\top u=-|\alpha(t)|^\top Ex,\quad \alpha(t):=r+\hat B^\top p(t),
\end{align*}
equivalently when~\eqref{K(t)} holds. Combining~\eqref{J_proof} and~\eqref{ineq_proof},
\begin{align}\label{final_proof}
    J(t,x)&\le\mathds E^{t,x}\Big[\int_t^T\big(s^\top x(\tau)+r^\top u(\tau)\big)d\tau\Big]\\
    &=C(t,x,u).\notag
\end{align}
Since~\eqref{final_proof} holds with equality if and only if~\eqref{K(t)} is satisfied, and $u^*=-K(t)x$ with $K(t)$ deterministic and satisfying~\eqref{K(t)} is admissible by Lemma~\ref{lem_moments} $(ii)$, statement $(ii)$ also follows. %
\end{proof}
We conclude this section with an extension to random jump sizes.
\begin{rem}\label{rem_random}
    {The jump sizes may also be random, provided they do not depend on the state or the input. Suppose that at each event of type $j$ the state jumps by $F_j(Q)$, where $Q$ is drawn independently at each event, independently of $w$ and of the past, with $F_j(Q)\geq0$ almost surely and $\mathds E\|F_j(Q)\|^2<\infty$. For an affine $J$, the jump term of the generator becomes $\lambda_j(x,u)\,p^\top\bar F_j$, with $\bar F_j=\mathds E[F_j(Q)]$~\cite[Sec. 5.1]{book_jump_diff}, so all results hold with $F$ replaced by $\bar F=[\bar F_1\ \cdots\ \bar F_{n_p}]$. The value function and the optimal policy thus depend on the distribution of the jump sizes only through its mean.}
\end{rem}
To illustrate Remark~\ref{rem_random}, consider glucose regulation, where meals are spontaneous events that raise the blood glucose concentration.
\begin{exmp}
{Suppose that each meal is} {either} a snack raising glucose by $20$ mg/dL or a full meal raising it by $60$ mg/dL. {Then} the size is $(1-Q)\,20+Q\,60${, where} $Q$ {is} a Bernoulli random variable with parameter $p_q${, the probability that a meal is a full meal. For} $p_q=0.7${, this} gives $\bar F_j=0.3\cdot20+0.7\cdot60=48$ mg/dL. {Hence the value function and the optimal policy are the same as if every meal raised glucose by exactly $48$ mg/dL.}
\end{exmp}
\section{Average Infinite-Horizon $L_1$ Optimal Control {Problem}} \label{sec_avg}
In this section we consider the problem of minimizing the long-run average expected cost. This is the natural criterion for systems that are repeatedly excited by events. {If $\mu=0$,} every event is triggered by the state or the input. Indeed, if $x(t)=0$, then $u(t)=0$ by~\eqref{input_bound}, so that $\lambda(x,u)=0$, and since the drift and diffusion terms also vanish, the state remains at the origin. Every policy that drives the mean state to zero {then} has zero average cost, and the average cost does not distinguish between such policies. {The average cost is therefore informative when $F\mu\neq0$, that is, when spontaneous events keep exciting the system.} The optimal control problem is
\begin{align}\label{avg_prob}
    &\min_{u\in\mathcal U(x(\cdot))}\ \limsup_{T\to\infty}\frac1T\int_0^T\mathds E^{x_0}\big[s^\top x(t)+r^\top u(t)\big]dt \notag\\
    &~~~\text{Subject to}~\eqref{sys_dyn},\hspace{1mm} x_0\in \mathds R^n_+, \hspace{1mm} u\in \mathcal U(x(\cdot)).
\end{align}
The accumulated cost is divided by $T$ because, when $F\mu\neq0$, spontaneous events occur at a positive rate under every policy, so the accumulated cost does not remain bounded as $T\to\infty$ in general. %
The next theorem characterizes the optimal average cost and the optimal control policy in terms of the HJB equation of the average cost problem{, see, e.g.,}~\cite[]{robin1983long}.%
\begin{thm}\label{thm_avg}
    Let the matrices $A, D_k\in \mathbb R^{n \times n}$, $B\in \mathbb R^{n \times m}$, $F_j \in \mathbb R^n$, with $k=1,\dots n_w$, $j=1, \dots n_p$ satisfy the conditions in Assumption~\ref{ass_1} and consider $s\in\mathds R^n$, $r\in\mathds R^m$, $\hat A= A+FM$, and $\hat B=B+FL$. Suppose that~\eqref{nonneg_ass} holds and that there exists $p\in\mathds R^n_+$ such that
    \begin{align}\label{ARE_avg}
        \scalebox{.97}{$0=s^\top+p^\top \hat A-\big|r^\top+p^\top \hat B\big|E$}.
    \end{align}
    Then the following hold:
    \begin{enumerate}[(i)]
        \item The optimal value of~\eqref{avg_prob} is $\rho=p^\top F\mu$, independently of $x_0$.
        \item An optimal control policy is $u^*(t)=-Kx(t)$ with
        \begin{align}\label{K_avg}
        K\in\mathrm{diag}\big(\mathrm{sign}(r+\hat B^\top p)\big)E.
        \end{align}
        \end{enumerate}
\end{thm}
{The proof of Theorem~\ref{thm_avg} relies on the following lemma, which bounds the solution of~\eqref{ODE_jump} by the solution of~\eqref{ARE_avg}.}

\begin{lem}\label{lem_sandwich}
{Let Assumption~\ref{ass_1} and condition~\eqref{nonneg_ass} hold, let $p\in\mathds R^n_+$ solve~\eqref{ARE_avg}, and let $p_T$ be the solution of~\eqref{ODE_jump} on $[0,T]$. Choose $\delta>0$ such that $s-E^\top|r|\ge\delta p$, which is possible by~\eqref{nonneg_ass}. Then $(1-e^{-\delta(T-t)})p\le p_T(t)\le p$ for all $t\in[0,T]$. In particular, $p$ is the unique nonnegative solution of~\eqref{ARE_avg}.}
\end{lem}
\begin{proof}
{Let $q(\tau)=p_T(T-\tau)$, so that $\dot q=f(q)$, $q(0)=0$, with $f(q)=s+\hat A^\top q-E^\top|r+\hat B^\top q|$. Since $E\ge0$, $f(q)=\min_{\sigma\in\{-1,1\}^m}g_\sigma(q)$ componentwise, where $g_\sigma(q)=s-E^\top\mathrm{diag}(\sigma)r+(\hat A-\hat B\,\mathrm{diag}(\sigma)E)^\top q$. The off-diagonal entries of $\hat A-\hat B\,\mathrm{diag}(\sigma)E$ are bounded below by those of $\hat A-|\hat B|E$, which are nonnegative by Lemma~\ref{lem_metzler}. Hence $f$ is quasimonotone, that is, $q\le q'$ and $q_i=q_i'$ imply $f_i(q)\le f_i(q')$, and globally Lipschitz, so the comparison theorem for cooperative systems~\cite[]{smith_monotone} applies. Since $f(p)=0$ and $q(0)=0\le p$, it gives $q(\tau)\le p$. Moreover, $f$ is concave as a minimum of affine maps, so for $a\in[0,1]$, $f(ap)\ge af(p)+(1-a)f(0)=(1-a)(s-E^\top|r|)\ge\delta(1-a)p$. With $a=1-e^{-\delta\tau}$, the function $\underline p(\tau)=(1-e^{-\delta\tau})p$ satisfies $\dot{\underline p}=\delta e^{-\delta\tau}p\le f(\underline p)$ and $\underline p(0)=q(0)$, so $\underline p(\tau)\le q(\tau)$. If $p'\ge0$ is another solution of~\eqref{ARE_avg}, the same bounds give $q(\tau)\to p$ and $q(\tau)\to p'$ as $\tau\to\infty$, so $p=p'$.}
\end{proof}

Next we prove Theorem~\ref{thm_avg}.
\begin{proof} 
    Assume that there exists $p\in\mathds R^n_+$ such that~\eqref{ARE_avg} holds, and define $J(x)=p^\top x$. Since $J\in C^{2}(\mathds R^n_+)$, by Dynkin’s formula~\cite[Ch. III]{viscosity_fleming} and using Lemma~\ref{lem_moments}, for every $T>0$,
    \begin{align*}
        \mathds E^{x_0}\big[J(x(T))\big]=J(x_0)+\mathds E^{x_0}\Big[\int_0^T\mathcal G^uJ(x(t))\,dt\Big],
    \end{align*}
    where the operator $\mathcal G^u$ applied to $J$ is
    \begin{align*}
        &\mathcal G^uJ=(Ax+Bu)^\top\partial_xJ\\
        &~~~~~+\frac12\sum_{k=1}^{n_w}\mathrm{Tr}\big(D_kxx^\top D_k^\top\partial_x^2J\big)\\
        &~~~~~~~~~~+\sum_{j=1}^{n_p}\lambda_j(x,u)\big[J(x+F_j)-J(x)\big],
    \end{align*}
    {with $\lambda$ as in~\eqref{event_rates}}. Substituting $J(x)=p^\top x$, the second-order term vanishes ($\partial_x^2J=0$), each jump term becomes $\lambda_j(x,u)\,p^\top F_j$, and the stochastic integrals have zero expectation by Lemma~\ref{lem_moments}. This gives
    \begin{align}\label{avg_dynkin}
        &\mathds E^{x_0}\big[p^\top x(T)\big]=p^\top x_0\\
        &~~~~~~~~~~~~+\mathds E^{x_0}\Big[\int_0^T\Big(p^\top\big(\hat Ax(t)+\hat Bu(t)\big)+p^\top F\mu\Big)dt\Big].\notag
    \end{align}
    Observe that, for $x\in\mathds R^n_+$, the right-hand side of~\eqref{ARE_avg} can be expressed as
    \begin{align*}
        0=\min_{|u|\le Ex}\Big\{s^\top x+r^\top u+p^\top\big(\hat Ax+\hat Bu\big)\Big\},
    \end{align*}
    or equivalently $\rho=\min_{|u|\le Ex}\{s^\top x+r^\top u+\mathcal G^uJ(x)\}$, which is the HJB equation of the average cost problem, see, e.g.~\cite[]{robin1983long}. {The argument below verifies optimality directly and does not rely on this result.} Thus, since $x(t)\in\mathds R^n_+$ by Theorem~\ref{thm_pos}, for any $u\in\mathcal U(x(\cdot))$
    \begin{align}\label{avg_ineq}
       0\le s^\top x+r^\top u+p^\top\big(\hat Ax+\hat Bu\big), 
    \end{align}
    with equality if and only if $\alpha^\top u=-|\alpha|^\top Ex$, $\alpha=r+\hat B^\top p$, that is, when~\eqref{K_avg} holds. Combining~\eqref{avg_dynkin} and~\eqref{avg_ineq},
    \begin{align}\label{avg_bound}
        &\mathds E^{x_0}\Big[\int_0^T\big(s^\top x(t)+r^\top u(t)\big)dt\Big]\ \\
        &~~~~~~~~~~~~~~~\ge\ \rho\,T+p^\top x_0-\mathds E^{x_0}\big[p^\top x(T)\big],\notag
    \end{align}
    with equality if and only if~\eqref{K_avg} holds. {Under $u^*$, which is admissible by Lemma~\ref{lem_moments} $(ii)$, equality holds in~\eqref{avg_bound}, and since $p\ge0$ and $x(T)\ge0$ by Theorem~\ref{thm_pos}, $\mathds E^{x_0}\big[\int_0^T(s^\top x(t)+r^\top u^*(t))\,dt\big]\le\rho T+p^\top x_0$. Dividing by $T$, the cost of $u^*$ in~\eqref{avg_prob} is at most $\rho$. Now let $u\in\mathcal U(x(\cdot))$ be arbitrary. By Theorem~\ref{thm_finite} with horizon $T$, $\mathds E^{x_0}\big[\int_0^T(s^\top x(t)+r^\top u(t))\,dt\big]\ge p_T(0)^\top x_0+\int_0^Tp_T(t)^\top F\mu\,dt$. Since $p_T(0)^\top x_0\ge0$ and $F\mu\ge0$, Lemma~\ref{lem_sandwich} shows that the right-hand side is at least $\rho\big(T-(1-e^{-\delta T})/\delta\big)$. Dividing by $T$ and taking the upper limit, the cost of $u$ in~\eqref{avg_prob} is at least $\rho$. This proves $(i)$ and $(ii)$.}
\end{proof}
\begin{rem}
{Theorem~\ref{thm_avg} requires no transversality condition. Combining the two bounds in its proof, the optimal policy satisfies $\mathds E^{x_0}[p^\top x(T)]\le p^\top x_0+\rho/\delta$ for all $T\ge0$, so $p^\top x$ remains bounded in mean under $u^*$. Moreover, by Lemma~\ref{lem_sandwich}, $p_T(t)\to p$ as $T-t\to\infty$, so the state-dependent part of the finite-horizon value function of Theorem~\ref{thm_finite} approaches $J(x)=p^\top x$, which solves the HJB equation in the proof of Theorem~\ref{thm_avg}. The optimal policy of the finite-horizon problem also converges to that of the average-cost problem at every index where the corresponding entry of $r+\hat B^\top p$ is nonzero.}
\end{rem}

Theorem~\ref{thm_avg} assumes that~\eqref{ARE_avg} has a nonnegative solution. As in the deterministic case~\cite[]{TAC_LR}, existence is guaranteed by a stabilizability condition on the mean dynamics, and the solution can be computed by linear programming.
\begin{defn}\label{def_stab}
    The pair $(\hat A,\hat B)$ with $\hat A=A+FM$ and $\hat B=B+FL$ as in~\eqref{sys_dyn2} is $E$-stabilizable if there exists $K\in\mathds R^{m\times n}$ with $|K|\le E$ such that $\hat A-\hat BK$ is Hurwitz.
\end{defn}
\begin{rem}
    $E$-stabilizability of $(\hat A,\hat B)$ can be verified by the feasibility of the linear program $\hat A\xi+\hat Bv\le-\mathds 1$, $-E\xi\le v\le E\xi$, $\xi\ge0$.
\end{rem}
\begin{lem}\label{lem_LP}
Suppose that~\eqref{nonneg_ass} holds and that $(\hat A,\hat B)$ is $E$-stabilizable. Then~\eqref{ARE_avg} has a solution $p\ge0$. The vector $p\ge0$ solves~\eqref{ARE_avg} if and only if $p$ maximizes the linear program
\begin{align}
    &\mathrm{Maximize}\hspace{1mm}\mathds 1^\top p\text{ over }p\in\mathds R^n_+,\ \zeta\in\mathds R^m_+\\
    &\mathrm{Subject}~\mathrm{to }~\hat A^\top p\ge E^\top\zeta-s, \notag \\
    &~~~~~~~~~~~~-\zeta\le r+\hat B^\top p\le\zeta. \notag
\end{align}
\end{lem}
\begin{proof}
    Equation~\eqref{ARE_avg} is the algebraic equation of the deterministic LR problem for $(\hat A,\hat B)$ without discount. The result therefore follows from~\cite[Cor. 8 and Thm. 9]{TAC_LR}, together with Lemma~\ref{lem_metzler}.
\end{proof}

We conclude this section by interpreting the optimal average cost and relating Theorem~\ref{thm_avg} to the undiscounted problem of~\cite[]{stochastic_LR}.
\begin{rem}\label{rem_total}
The optimal average cost $\rho=p^\top F\mu=\sum_j\mu_j\,p^\top F_j$ has a simple interpretation, since spontaneous events of type $j$ occur at rate $\mu_j$ and each one adds $p^\top F_j$ to the cost to go{. It is the stationary counterpart of the term $c(t)$ in Theorem~\ref{thm_finite}}. As in Section~\ref{sec_fin_hor}, $\rho$ and the policy~\eqref{K_avg} do not depend on $D_k$. Moreover, $\rho$ does not depend on $x_0$, whose effect on the accumulated cost is the term $p^\top x_0$ in~\eqref{avg_bound}, which vanishes after dividing by $T$. If $\mu=0$, then $\rho=0$, and the average cost does not distinguish between policies that drive the mean state to zero. The informative criterion is then the undiscounted total cost $\lim_{T\to\infty}\mathds E^{x_0}\big[\int_0^T(s^\top x(t)+r^\top u(t))\,dt\big]$. {Its optimal value is $p^\top x_0$, attained by the same policy~\eqref{K_avg}. Indeed, under $u^*$,~\eqref{avg_bound} holds with equality and $\rho=0$, so the total cost is at most $p^\top x_0$. For any $u\in\mathcal U(x(\cdot))$, the running cost is nonnegative by~\eqref{nonneg_ass}, so by Theorem~\ref{thm_finite} and Lemma~\ref{lem_sandwich} the total cost is at least $p_T(0)^\top x_0\ge(1-e^{-\delta T})p^\top x_0$ for every $T$.} This recovers the undiscounted case of~\cite[Thm. 4]{stochastic_LR}, with $(A,B)$ replaced by $(\hat A,\hat B)$.
\end{rem}

\section{Examples}\label{sec:examples}
\subsection{Population Dynamics with Migration and Harvesting}
Jump-diffusion models have been used to model population dynamics subject to environmental fluctuations and random immigration events~\cite[]{palau2017continuous}. Additionally, related models have been studied in a spatial setting to account for migration between regions~\cite[]{evans2013stochastic,engen2007stochastic}, as well as in the context of optimal harvesting~\cite[]{engen2017spatial,hening2020harvesting}. Consider $n$ geographical regions and let $x_i\geq 0$ denote the number of individuals of a given species in region $i\in\{1,\ldots,n\}$. As in~\cite[]{evans2013stochastic,engen2007stochastic}, we model the population abundance as a continuous variable. For each $i\in\{1,\ldots,n\}$, the dynamics are given by
\begin{align*}\label{eq:population_dyn}
dx_i = \Big(\xi_ix_i+\sum_{j\neq i}(m_{ji}x_j-m_{ij}x_i)-v_i\Big)dt+\sigma_ix_i dw_i+f_idP_i,
\end{align*}
where $\xi_i$ is the net population growth coefficient accounting for reproduction and mortality, $m_{ij}\geq 0$ is the migration rate coefficient from region $i$ to region $j$, such that $m_{ij}x_i$ is the number of individuals migrating per unit time, and $v_i$ is the number of individuals harvested per unit time in region $i$. The multiplicative Brownian noise $\sigma_ix_i$ represents environmental fluctuations, and $P_i$ counts immigration events into region $i$ from outside the considered geographical regions, occurring at rate $\mu_i$. Here, $f_i$ represents individuals arriving at each immigration event from outside the geographical regions. We take the Poisson processes to be mutually independent and independent of the Brownian motions. As in~\cite[]{engen2007stochastic,hening2020harvesting}, we neglect demographic stochasticity associated with individual birth and death events, since its variance grows linearly with the population while that of environmental fluctuations grows quadratically. As in~\cite[]{engen2017spatial,hening2019optimal}, we take the harvesting rate to be proportional to the number of individuals in each region, i.e., $v_i=h_ix_i$, where $h_i$ is a controlled harvesting coefficient satisfying $0\leq h_i\leq \bar h_i$. To write the dynamics in the form of~\eqref{sys_dyn}, define $u_i=v_i-\frac{\bar h_i}{2}x_i$. Then $|u|\leq Ex$, where $E=\frac{1}{2}\mathrm{diag}(\bar h_1,\ldots,\bar h_n)$, and the entries of $A$ are given by
\vspace{-2pt}
\begin{align*}
\scalebox{.99}{$A_{ii}=\xi_i-\sum_{j\neq i}m_{ij}-\frac{\bar h_i}{2},\quad A_{ij}=m_{ji},\quad i\neq j.$}
\end{align*}
Moreover, $B=-I$, $D_i=\sigma_ie_ie_i^\top$, where $e_i$ is the $i$th standard basis vector, $F=\mathrm{diag}(f_1,\ldots,f_n)$, and $M=L=0$. Assumption~\ref{ass_1} holds, since $A-|B|E$ is Metzler, each $D_i$ is diagonal, $F\geq 0$, and $M-|L|E=0$.
\begin{figure}[t]
\centering
\resizebox{0.79\columnwidth}{!}{%
\begin{tikzpicture}[font=\scriptsize, >={Stealth[length=1.6mm]},
  region/.style={draw=black!60, rounded corners=1pt, line width=0.4pt},
  flow/.style={->, thick, black!75},
  harvest/.style={->, thick, red!65!black}]

\draw[region, ] (0,0) rectangle (1.35,1.58);
\draw[region, ] (2.45,0) rectangle (3.80,1.58);
\draw[region, ] (4.90,0) rectangle (6.25,1.58);
\draw[region, ] (7.35,0) rectangle (8.70,1.58);
\draw[region, ] (2.45,2.85) rectangle (3.80,4.43);
\foreach \i/\a in {1/0.675,2/3.125,3/5.575,4/8.025}{
  \node[anchor=north, inner sep=0.5pt] at (\a,1.55) {{Region \i}};
  \node[inner sep=1pt] at (\a,0.16) {$x_\i,\ \xi_\i,\sigma_\i$};}
\node[anchor=north, inner sep=0.5pt] at (3.125,4.40) {Region 5};
\node[inner sep=1pt] at (3.125,3.01) {$x_5,\ \xi_5,\sigma_5$};

\foreach \a in {0.675,5.575}{
  \begin{scope}[shift={(\a,0.80)}]
    \clip[rounded corners=1pt] (-0.61,-0.46) rectangle (0.61,0.46);
    \node[inner sep=0pt] at (-0.18,0) {\includegraphics[width=1.50cm]{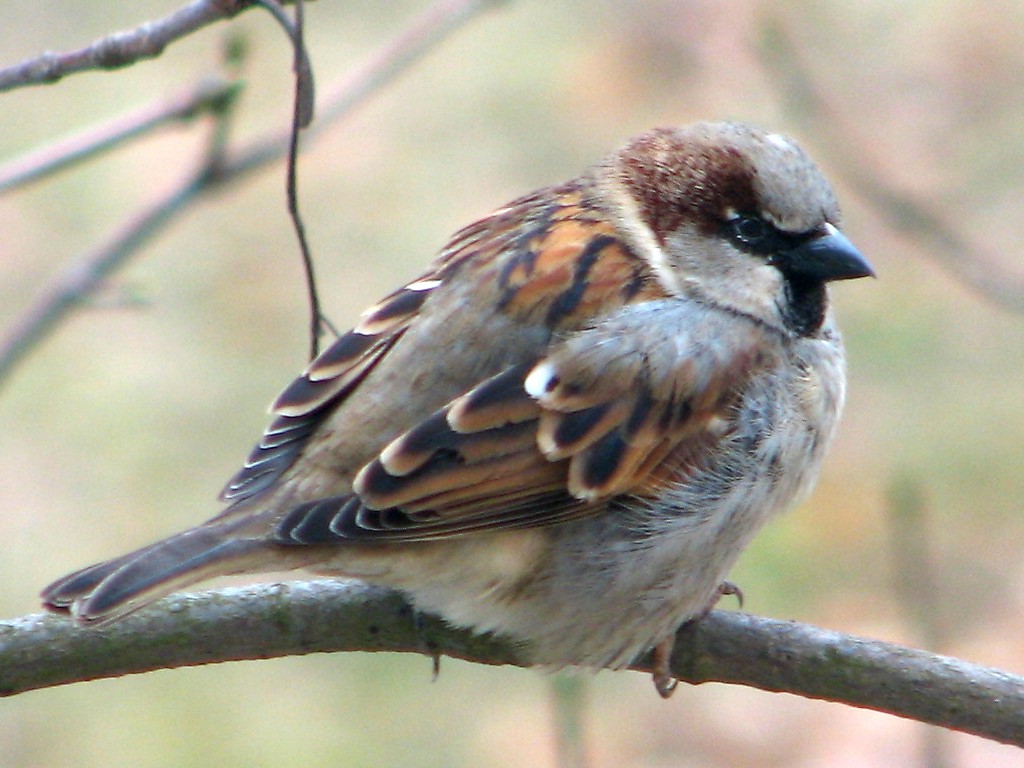}};
  \end{scope}}
\foreach \a in {3.125,8.025}{
  \begin{scope}[shift={(\a,0.80)}]
    \clip[rounded corners=1pt] (-0.61,-0.46) rectangle (0.61,0.46);
    \node[inner sep=0pt] at (-0.26,0) {\includegraphics[width=1.80cm]{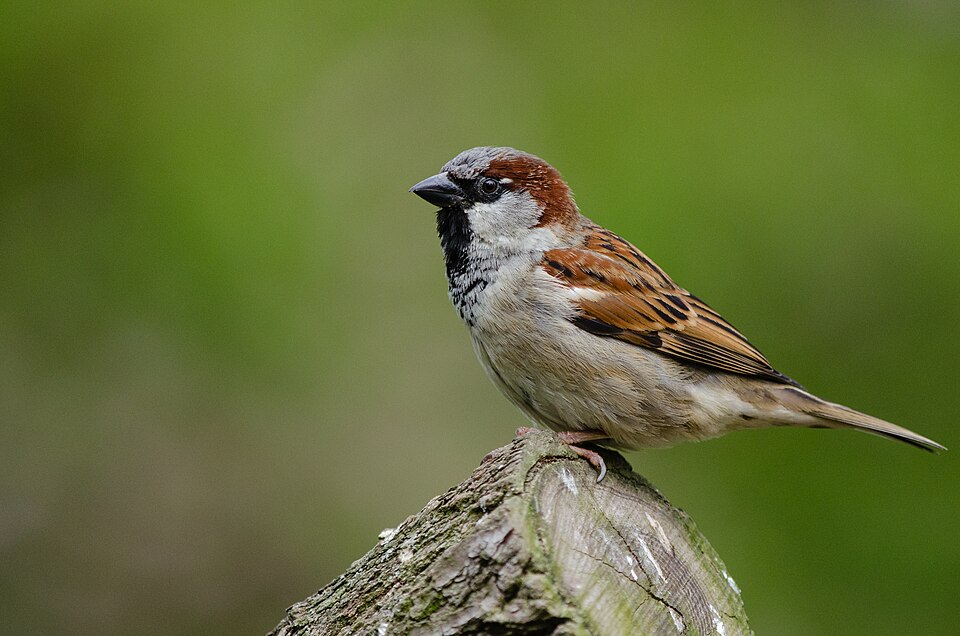}};
  \end{scope}}

\begin{scope}[shift={(3.125,3.65)}]
  \clip[rounded corners=1pt] (-0.61,-0.46) rectangle (0.61,0.46);
  \node[inner sep=0pt] at (-0.26,0) {\includegraphics[width=1.80cm]{side_view_sparrow.jpg}};
\end{scope}

\draw[flow] (1.35,0.98) -- node[above, inner sep=1.5pt] {$m_{12}x_1$} (2.45,0.98);
\draw[flow] (2.45,0.60) -- node[below, inner sep=1.5pt] {$m_{21}x_2$} (1.35,0.60);
\draw[flow] (3.80,0.98) -- node[above, inner sep=1.5pt] {$m_{23}x_2$} (4.90,0.98);
\draw[flow] (4.90,0.60) -- node[below, inner sep=1.5pt] {$m_{32}x_3$} (3.80,0.60);
\draw[flow] (6.25,0.98) -- node[above, inner sep=1.5pt] {$m_{34}x_3$} (7.35,0.98);
\draw[flow] (7.35,0.60) -- node[below, inner sep=1.5pt] {$m_{43}x_4$} (6.25,0.60);

\draw[flow] (2.88,1.58) -- node[left, inner sep=1.5pt] {$m_{25}x_2$} (2.88,2.85);
\draw[flow] (3.37,2.85) -- node[right, inner sep=1.5pt] {$m_{52}x_5$} (3.37,1.58);

\foreach \i/\a in {1/0.675,3/5.575,4/8.025}{
  \draw[flow] (\a,2.13) -- node[right, inner sep=1.5pt] {$\mu_\i$} (\a,1.58);}
\draw[flow] (1.84,2.05) -- node[below left, inner sep=1pt, pos=0.35] {$\mu_2$} (2.45,1.58);
\draw[flow] (3.125,4.98) -- node[right, inner sep=1.5pt] {$\mu_5$} (3.125,4.43);

\foreach \i/\a in {1/0.675,2/3.125,3/5.575}{
  \draw[harvest] (\a,0) -- node[right, inner sep=1.5pt] {$v_\i$} (\a,-0.52);}
\node[text=red!65!black] at (3.125,-0.73) {harvesting};
\node[align=center, text=black!70] at (8.025,-0.45) {$v_4=0$\\no harvesting};
\node[anchor=west, align=center, text=black!70] at (3.88,3.64) {$v_5=0$\\no harvesting};

\end{tikzpicture}}
\caption{Bird populations in five regions, $i,j\in\{1,\ldots,5\}$. Migration from $i$ to $j$ occurs at rate $m_{ij}x_i$, $i\neq j$, and immigration events at rate $\mu_i$, with $f_i$ birds per event. Net growth and environmental fluctuations are characterized by $\xi_i$ and $\sigma_i$, respectively. Harvesting satisfies $0\leq v_i\leq\bar h_ix_i$, with $v_4=v_5=0$ (House sparrow photographs from Wikimedia Commons by Mathias Appel (CC0 1.0) and romanm (public domain)).}
\label{fig:bird_model}
\end{figure}
For a numerical illustration, we consider a bird population distributed over five regions connected as in Fig.~\ref{fig:bird_model}. This spatial structure is motivated by observations of house sparrow populations in~\cite[]{ranke2021spatial}, in which dispersal occurs predominantly between nearby regions. We assume symmetric migration between neighboring regions and choose $m_{ij}=m_{ji}=0.05$ yr$^{-1}$ for the connections shown in Fig.~\ref{fig:bird_model}, with the remaining migration coefficients equal to zero. Following~\cite[]{engen2007stochastic}, which reports typical environmental variance parameters of approximately $0.01$ for birds and mammals, we take $\sigma_i=0.1$ yr$^{-1/2}$ for all $i\in\{1,\ldots,5\}$. The remaining parameters are chosen for illustration. We take $\xi_i=-0.2$ yr$^{-1}$, corresponding to an expected annual decline of approximately $18\%$
We take $x_i(0)=15000$ for all $i\in\{1,\ldots,5\}$, which is the stationary expected number of individuals in each region without harvesting\footnote{Under any admissible policy, $\mathds{E}[x_i(t)]\geq10000$ for all $t\geq0$. Hence, by Jensen's inequality, the ratio of the expected demographic and environmental variance contributions satisfies $0.3\mathds{E}[x_i(t)]/(0.01\mathds{E}[x_i^2(t)])\leq0.003$, where $0.3$ is the upper estimate of the demographic variance parameter reported in~\cite[]{engen2007stochastic}.}.

We choose the running cost
\begin{equation*}
\ell(x,v)=x_1+0.3x_2+0.3x_3+x_4+0.3x_5+2(v_1+v_2+v_3),
\end{equation*}
where the first five terms penalize the number of birds in each region and the remaining terms represent harvesting costs. Regions 1 and 4 contain crops that are more sensitive to damage caused by birds than those in regions 2, 3, and 5. Substituting $v=Ex+u$ gives $s=(1.1,0.4,0.4,1,0.3)^\top$ and $r=(2,2,2,0,0)^\top$. Since $s>E^\top|r|$ and $\hat A=A$ is Hurwitz, the mean dynamics are $E$-stabilizable and, by Lemma~\ref{lem_LP}, Theorem~\ref{thm_avg} applies. Note that the diagonal structure of $E$ implies that the optimal feedback is decentralized, i.e., the harvesting rate in each region depends only on the population in that region.

For the infinite-horizon problem, solving~\eqref{ARE_avg} gives $p\approx(3.7004,1.9028,2.0388, $ $ 4.4078,1.5806)^\top$. Since $\hat B=-I$ and $r_i=2$ for $i\in\{1,2,3\}$, the optimal input given by Theorem~\ref{thm_avg} is $u_i^*=-\mathrm{sign}(2-p_i)E_{ii}x_i$ for these regions. Equivalently, $v_1^*=0.1x_1$, $v_3^*=0.1x_3$, and $v_2^*=v_4^*=v_5^*=0$. Although regions 2 and 3 have identical population and harvesting cost coefficients and both neighbor a region where harvesting is not permitted, harvesting is only carried out in region 3 as it neighbors the more sensitive region 4.

\begin{figure}[h]
    \centering
    \includegraphics[width=0.75\columnwidth]{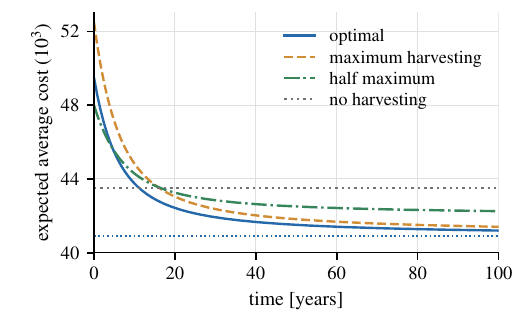}
    \caption{Expected average costs under the optimal and fixed policies. The blue dotted horizontal line indicates the optimal average cost $\rho$.}
    \label{exmp_population_avg}
\end{figure}

The stationary expected numbers of birds are approximately $(10536,13754,10994,$ $14199,14751)^\top$ under the optimal policy. Note that harvesting in regions 1 and 3 also reduces the expected number of birds in the remaining regions due to migration. The optimal average cost is $\rho=p^\top F\mu\approx40891.16$. In comparison, the average costs obtained by harvesting at the maximum rate in regions 1-3, harvesting at half the maximum rate in these regions, and not harvesting are $40993.47$, $42000.79$, and $43500$, respectively. Fig.~\ref{exmp_population_avg} shows the convergence of the expected average costs over a period of $100$ years, obtained from the mean dynamics.

\begin{figure}[h]
    \centering
    \includegraphics[width=0.75\columnwidth]{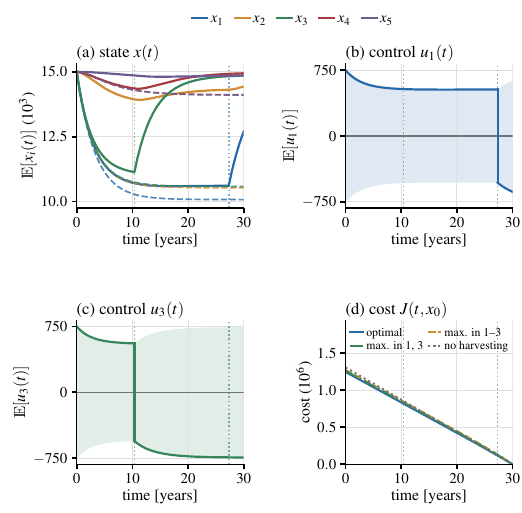}
    \caption{Population control with $T=30$ years. (a) Expected number of birds $\mathds E[x_i(t)]$ under the optimal policy (solid) and maximum harvesting in regions 1-3 (dashed). (b) and (c) Expected optimal inputs $\mathds E[u_1(t)]$ and $\mathds E[u_3(t)]$ and their bounds $\pm E_{ii}\mathds E[x_i(t)]$ (shaded). (d) Expected cost $J(t,x_0)$ of the optimal policy and corresponding costs of the fixed policies.}
    \label{exmp_population_finite}
\end{figure}

We also consider the finite-horizon problem with $T=30$ years. Theorem~\ref{thm_finite} gives the same expression for the optimal input as in the infinite-horizon case, with $p$ replaced by $p(t)$ obtained by solving~\eqref{ODE_jump}. At $t=0$, we obtain $p(0)\approx(3.6990,1.8994,$ $2.0359,4.4017,1.5763)^\top$. As $t$ approaches $T$, the remaining time over which an additional bird contributes to the running cost decreases. Consequently, harvesting in regions 1 and 3 stops when $p_1(t)$ and $p_3(t)$ reach $2$, at around $t=27.31$ and $t=10.36$ years, respectively. The expected cost is $J(0,x_0)\approx1243510$, of which $p(0)^\top x_0\approx204185$ is due to the birds initially present in the five regions and $c(0)\approx1039326$ is due to immigration. Harvesting at the maximum rate in regions 1 and 3 throughout the horizon, harvesting at the maximum rate in regions 1-3, and not harvesting give expected costs of approximately $1257692$, $1270968$, and $1305000$, respectively. Fig.~\ref{exmp_population_finite} shows the expected population trajectories, optimal inputs and costs, obtained from the mean dynamics.

\subsubsection{Large-Scale Population Control}
We now consider maintaining the bird population over $n=10^4$ regions arranged in a $100\times100$ grid, with the same values of $\xi_i$, $\sigma_i$, $f_i$, and $\mu_i$ as in the previous example. We distinguish four types of regions based on the sensitivity of the crops to bird damage (less sensitive or highly sensitive) and whether harvesting is permitted or not. We choose the running cost $\ell(x,v)=c^\top x+r^\top v$ with $c_i=0.3$ and $c_i=2$ for regions with less sensitive and highly sensitive crops, respectively, and set $(r_i,\bar h_i)=(2,0.1)$ if harvesting is permitted and $(r_i,\bar h_i)=(0,0)$ otherwise. Substituting $v=Ex+u$ gives $s_i=c_i+r_i\bar h_i/2$.

\begin{figure}[h!]
    \centering
    \includegraphics[width=0.75\columnwidth]{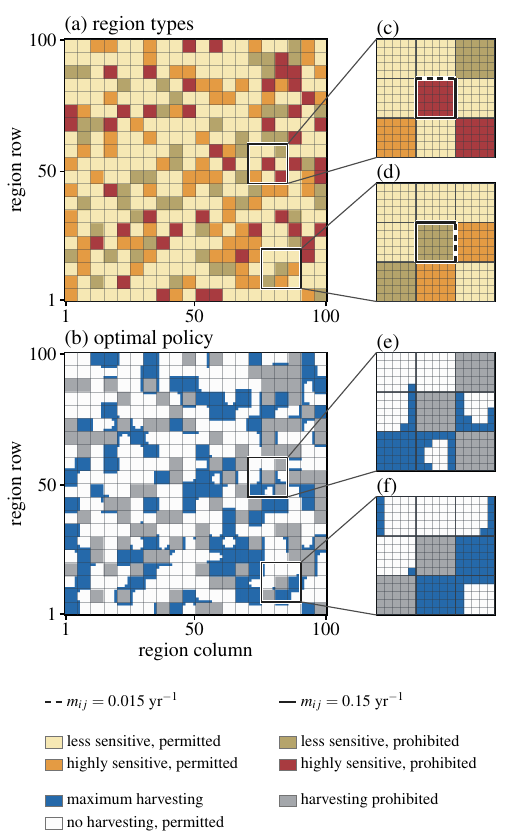}
    \caption{Population control over an infinite horizon for $10^4$ regions. (a) Region types, with each block consisting of $5\times5$ regions of the same type. (b) Optimal harvesting policy. (c) and (e) Enlargements around a block containing highly sensitive crops where harvesting is not permitted. (d) and (f) Enlargements around a block containing less sensitive crops where harvesting is not permitted.}
    \label{fig:bird_grid_average}
\end{figure}

To account for agricultural land extending over several regions, we divide the grid into $400$ blocks of $5\times5$ regions and independently assign one of the four types to each block. For blocks with less sensitive crops, the probabilities of harvesting being permitted and not permitted are $0.55$ and $0.125$, respectively, while for blocks with highly sensitive crops these probabilities are $0.20$ and $0.125$. We take $m_{ij}=m_{ji}=0.05$ yr$^{-1}$ for horizontally and vertically neighboring regions within each block. On the other hand, between each $5\times 5$ block, we consider different migration coefficients. Specifically, we independently assign to each boundary between neighboring blocks a common migration coefficient of either $0.015$ or $0.15$ yr$^{-1}$ with equal probability. We take the migration coefficients between non-neighboring regions to be zero. The resulting realization is shown in Fig.~\ref{fig:bird_grid_average}(a).

Solving the linear program in Lemma~\ref{lem_LP} gives maximum harvesting in all regions containing highly sensitive crops and in approximately $13\%$

The optimal average cost per region is $\rho/n\approx10728.88$, compared to $12213.75$ without harvesting and $10927.07$ with maximum harvesting in all regions where harvesting is permitted.

Finally, to demonstrate the effect of the spatial structure of the regions, we consider a policy with $v_i=0.1x_i$ and $v_i=\alpha x_i$ in regions containing highly sensitive and less sensitive crops where harvesting is permitted, respectively, and $v_i=0$ elsewhere. Choosing $\alpha\approx0.00947$ yr$^{-1}$ gives the same stationary expected total harvesting rate as under the optimal policy. Averaging the stationary expected numbers of birds over the regions containing highly sensitive crops where harvesting is not permitted gives approximately $14814$ under this policy and $14527$ under the optimal policy, compared to $15000$ without harvesting. Hence, the optimal policy achieves approximately $2.55$ times the population reduction in these regions without increasing the expected total harvesting rate.
\subsection{Infection Control}
\begin{figure}[h]
\centering
\resizebox{0.79\columnwidth}{!}{%
\begin{tikzpicture}[font=\scriptsize, >={Stealth[length=1.6mm]},
  room/.style={draw=black!60, rounded corners=3pt, line width=0.6pt},
  flow/.style={->, thick, black!75},
  trans/.style={->, thick, colon, bend left=60},
  isobox/.style={draw=orange!80!black, dashed, rounded corners=2pt, fill=orange!8},
  rate/.style={font=\footnotesize, inner sep=1pt}]

\draw[room, fill=blue!3] (0,0) rectangle (3.3,1.95);
\node[anchor=north west, font=\footnotesize\bfseries] at (0.05,1.92) {ICU};
\node[anchor=north east, text=black!70] at (3.25,1.92) {$N_1$ beds};
\begin{scope}[shift={(1.00,1.56)}]
  \fill[black!80, rounded corners=1pt] (0,0) rectangle (0.38,0.25);
  \draw[green!80!black, line width=0.5pt] (0.03,0.11) -- (0.11,0.11) -- (0.15,0.21) -- (0.19,0.04) -- (0.23,0.16) -- (0.26,0.11) -- (0.35,0.11);
\end{scope}
\fill[isobox] (2.22,0.12) rectangle (3.14,0.98);
\bed{0.20}{0.25}{colon}
\bed{1.25}{0.25}{healthy}
\bed{2.30}{0.25}{colon}
\draw[trans, bend left=60] (0.70,0.62) to node[rate, above, pos=0.5, text=colon]{$\beta_1$} (1.42,0.62);
\draw[trans, bend right=60, dashed, dash pattern=on 2.2pt off 1.3pt, line width=0.9pt] (2.42,0.66) to (1.78,0.66);
\node[rate, text=colon, anchor=south] at (2.25,0.99) {$(1-\varepsilon)\beta_1$};
\germ{0.37}{0.84}{0.085}
\node[anchor=south, text=green!35!black, inner sep=1pt, font=\footnotesize] at (0.37,1.02) {$h$};
\person{0.95}{2.4}{colon}
\person{1.22}{2.4}{healthy}
\person{1.49}{2.4}{healthy}
\node[anchor=west, text=black!75] at (1.62,2.58) {admissions};
\draw[flow] (1.22,2.35) -- node[rate, right, xshift=2pt]{$\mu_1$} (1.22,1.98);
\fill[white] (3.28,0.38) rectangle (3.32,1.02);

\begin{scope}[xshift=0.6cm]
\draw[room, fill=green!3] (3.9,0) rectangle (7.2,1.95);
\node[anchor=north west, font=\footnotesize\bfseries] at (3.95,1.92) {Ward};
\node[anchor=north east, text=black!70] at (7.15,1.92) {$N_2$ beds};
\bed{4.10}{0.25}{healthy}
\bed{5.15}{0.25}{colon}
\bed{6.20}{0.25}{healthy}
\draw[trans, bend left=60] (5.65,0.62) to node[rate, above, pos=0.5, text=colon]{$\beta_2$} (6.37,0.62);
\germ{5.32}{0.84}{0.085}
\node[anchor=south, text=green!35!black, inner sep=1pt, font=\footnotesize] at (5.32,1.02) {$h$};
\person{4.85}{2.4}{healthy}
\person{5.12}{2.4}{colon}
\person{5.39}{2.4}{healthy}
\node[anchor=west, text=black!75] at (5.52,2.58) {admissions};
\draw[flow] (5.12,2.35) -- node[rate, right, xshift=2pt]{$\mu_2$} (5.12,1.98);
\fill[white] (3.88,0.38) rectangle (3.92,1.02);
\fill[white] (7.18,0.38) rectangle (7.22,1.02);
\begin{scope}[shift={(8.35,0.42)}]
  \fill[brown!25, draw=black!60, line width=0.4pt] (0,0) rectangle (0.46,0.38);
  \fill[red!45!brown, draw=black!60, line width=0.4pt] (-0.07,0.38) -- (0.23,0.64) -- (0.53,0.38) -- cycle;
  \fill[brown!60] (0.17,0) rectangle (0.29,0.2);
  \node[anchor=north, inner sep=1pt] at (0.23,-0.02) {home};
\end{scope}
\draw[flow] (7.02,0.70) -- (8.27,0.70);
\node[rate, above] at (7.65,0.70) {$\gamma_2 x_2$};
\end{scope}

\draw[flow] (3.12,0.70) -- (4.68,0.70);
\node[rate, above] at (3.90,0.70) {$\gamma_1 x_1$};

\begin{scope}[shift={(0.35,-0.36)}]
  \fill[colon, rounded corners=1pt] (0,0) rectangle (0.28,0.11); \node[anchor=west] at (0.3,0.055) {colonized};
  \fill[healthy, rounded corners=1pt] (2.15,0) rectangle (2.43,0.11); \node[anchor=west] at (2.45,0.055) {not colonized};
  \draw[isobox] (4.55,-0.02) rectangle (4.83,0.13); \node[anchor=west] at (4.85,0.055) {isolated};
  \draw[->, thick, colon] (0,-0.27) -- (0.28,-0.27); \node[anchor=west] at (0.3,-0.27) {transmission};
  \germ{2.29}{-0.27}{0.065}
  \node[anchor=west] at (2.45,-0.27) {infection};
  \draw[->, thick, black!75] (4.55,-0.27) -- (4.83,-0.27); \node[anchor=west] at (4.85,-0.27) {patient flow};
\end{scope}
\end{tikzpicture}}
\caption{MRSA spread in a hospital. Colonized patients are admitted to the ICUs and wards with rates $\mu_1$, $\mu_2$, move from the ICUs to the wards with rate $\gamma_1x_1$ and go home with rate $\gamma_2x_2$. Each colonized patient colonizes other patients with rate $\beta_i$, reduced to $(1-\varepsilon)\beta_i$ if isolated, and develops an infection with rate $h$, which does not change $x_i$.}
\label{fig:mrsa_model}
\end{figure}
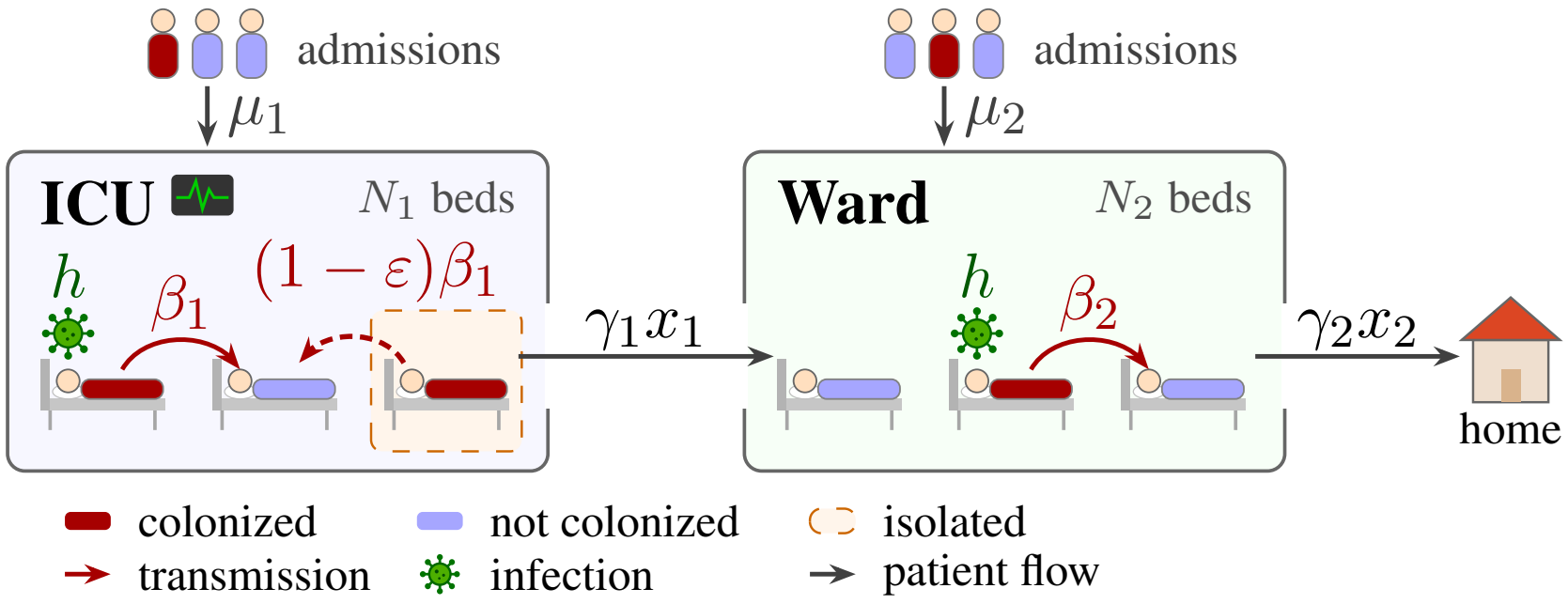
Consider a hospital with $N_1$ beds in intensive care units (ICUs) and $N_2$ beds in general wards, where methicillin-resistant \emph{Staphylococcus aureus} (MRSA) spreads between patients. Colonized patients usually have no symptoms, but they transmit MRSA and may develop an infection. For $i\in\{1,2\}$, let $x_i\geq0$ be the number of colonized patients in the ICUs ($i=1$) and in the wards ($i=2$), with time measured in days. Following the model of a hospital unit in~\cite[Eq.~(1)]{pelupessy2002assess} and the patient flow in~\cite[]{bootsma2006}, where patients move from the ICUs to the wards and then leave the hospital, we consider
\begin{align}\label{infection_dyn}
    dx_1&=-\gamma_1 x_1 dt+ dP_1\\
    dx_2&=(\gamma_1 x_1-\gamma_2 x_2)dt + dP_2,\notag
\end{align}
where $1/\gamma_i$ is the mean stay in unit $i$. Here $P_i$ counts the new colonized patients in unit $i$, who are either admitted colonized, with rate $\mu_i$, or colonized by one of the $x_i$ colonized patients, each with rate $\beta_i$. The process is illustrated in Fig.~\ref{fig:mrsa_model}. As in~\cite[]{pelupessy2002assess}, we assume that the beds are always occupied, and we neglect that only the $N_i-x_i$ patients who are not colonized can be colonized, since $x_i\ll N_i$. Moreover, in~\cite[]{pelupessy2002assess} each departure of a colonized patient decreases $x_i$ by one. Since~\eqref{sys_dyn} only allows nonnegative jumps, we replace these departures by the term $-\gamma_ix_i\,dt$, which decreases $x_i$ by the same amount on average. Since the cost is linear, this changes neither the expected cost nor the optimal policy.

To reduce transmission, colonized patients can be isolated. Let $v_i$ be the number of isolated patients in unit $i$. Since a screening test detects a fraction $\eta$ of the colonized patients, $0\leq v_i\leq\eta x_i$. An isolated patient transmits MRSA with rate $(1-\varepsilon)\beta_i$ instead of $\beta_i$~\cite[]{hubben2011}, so that $P_i$ has rate $\mu_i+\beta_i(x_i-v_i)+(1-\varepsilon)\beta_iv_i=\mu_i+\beta_i(x_i-\varepsilon v_i)$. Moreover, each colonized patient develops an infection with rate $h$~\cite[]{hubben2011}. Since an infected patient remains colonized, infections do not change $x$, and we count them in unit $i$ with $P_{2+i}$, which has rate $hx_i$. With a cost $C_{\text{inf}}$ per infection and $C_{\text{iso}}$ per day of isolation, the expected cost per day is $C_{\text{inf}}h(x_1+x_2)+C_{\text{iso}}(v_1+v_2)$. 

Let $v_i=\tfrac{\eta}{2}x_i+u_i$. Then $|u_i|\leq E_{ii}x_i$ with $E=\tfrac{\eta}{2}I$, where $u_i=E_{ii}x_i$ means that all detected patients are isolated and $u_i=-E_{ii}x_i$ that none is. The rate of $P_i$ becomes $\mu_i+\beta_i(1-\varepsilon\tfrac{\eta}{2})x_i-\varepsilon\beta_iu_i$, and the cost becomes $s^\top x+r^\top u$ with $s_i=C_{\text{inf}}h+C_{\text{iso}}\tfrac{\eta}{2}$ and $r_i=C_{\text{iso}}$. The model is then of the form (4) with $B=0$, $D_k=0$, $\mu=(\mu_1,\mu_2,0,0)$,
\begin{align*}
&\scalebox{.9}{$A=\begin{bmatrix}
    -\gamma_1& 0\\
    \gamma_1 & -\gamma_2
\end{bmatrix}, \hspace{1mm} F= \begin{bmatrix}
    1&0&0&0\\
    0&1&0&0
\end{bmatrix},$}\hspace{1mm}\scalebox{.9}{$M=\begin{bmatrix}
    \mathrm{\beta}_1(1-\varepsilon \tfrac{\eta}{2})&0\\
    0&\mathrm{\beta}_2(1-\varepsilon \tfrac{\eta}{2})\\
    h&0\\
    0&h
\end{bmatrix}, \hspace{1mm} L=\begin{bmatrix}
    -\varepsilon \beta_1&0\\
    0&-\varepsilon \beta_2\\
    0&0\\
    0&0
\end{bmatrix}$}.
\end{align*}

Assumption 1 holds, since $A$ is Metzler, $F\geq0$ and $M-|L|E\geq0$ reduces to $\beta_i(1-\varepsilon\eta)\geq0$. Moreover,~\eqref{nonneg_ass} holds since $s_i>E_{ii}r_i$. We consider one of the hospitals in~\cite[]{hubben2011}, with 693 beds in 5 ICUs of 9 beds and 36 wards of 18 beds, i.e., $N=(45,648)$, and mean stays of 3 and 7 days, i.e., $\gamma=(1/3,1/7)$. Since each patient who leaves is replaced, the ICUs admit $N_1\gamma_1=15$ patients per day from outside and the wards $N_2\gamma_2-N_1\gamma_1=77.6$, of which a fraction $q=0.055$ are colonized~\cite[]{hubben2011}. Hence $\mu_1=qN_1\gamma_1=0.83$ and $\mu_2=q(N_2\gamma_2-N_1\gamma_1)=4.27$. We take $\beta_1=0.5\gamma_1$ from the ICU data in~\cite[]{mcbryde2007}, and $\beta_2=\beta_1/3$, $h=0.0059$, $\eta=0.925$, $\varepsilon=0.8$, $C_{\text{iso}}=48.4$ USD and $C_{\text{inf}}=17{,}645$ USD from~\cite[]{hubben2011}. The horizon is $T=90$ days, starting from $x_0=(5,68)$, the expected number of colonized patients without isolation.

\begin{figure}[h]
    \centering
    \includegraphics[scale=0.75]{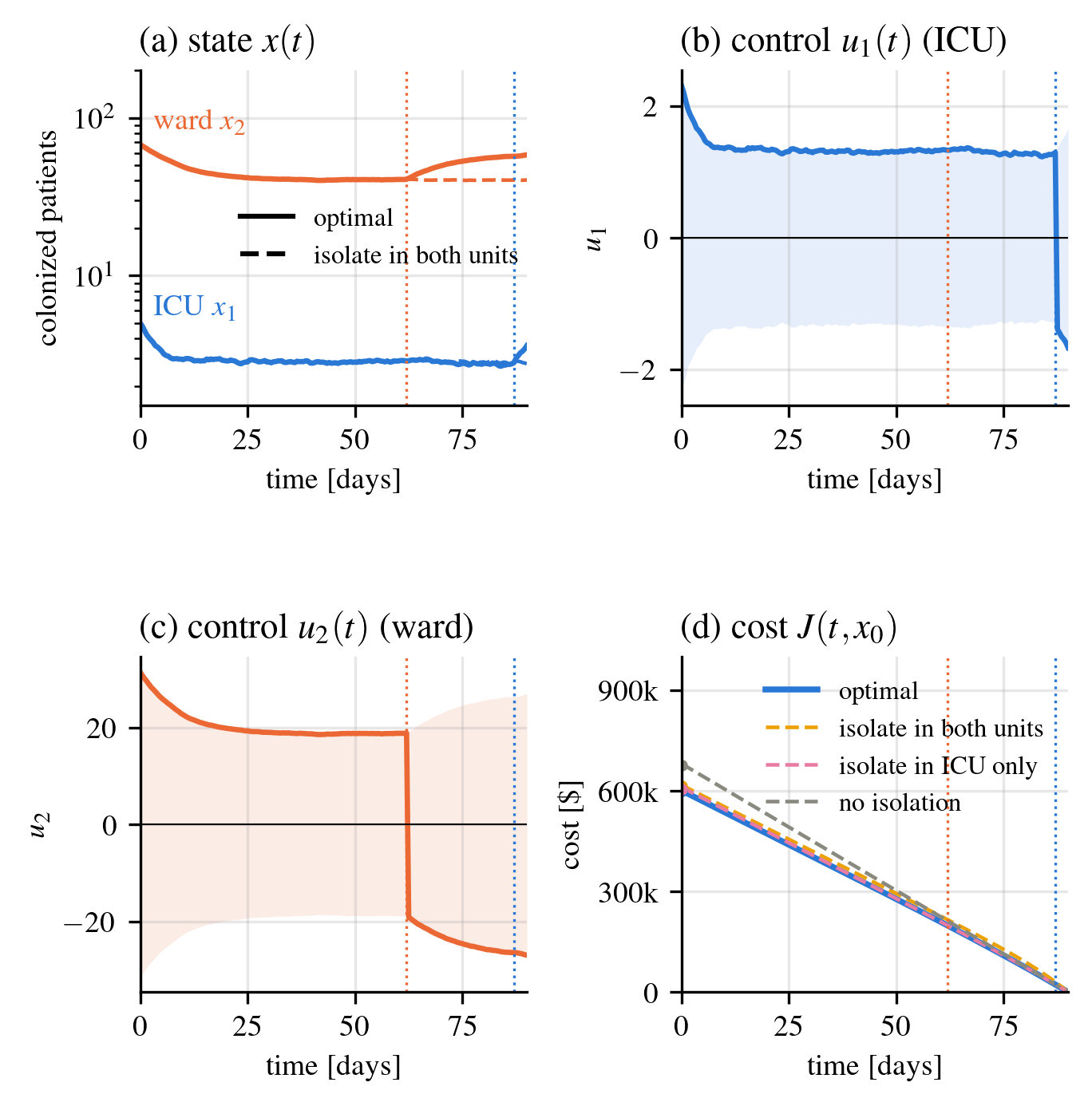}
    \caption{MRSA control, averages over 1000 simulations. (a) Colonized patients $x_1$, $x_2$ in the ICUs and wards. (b), (c) Optimal inputs $u_1$, $u_2$ and their bounds $\pm E_{ii}x_i$ (shaded). (d) Expected cost $J(t,x_0)$ of the optimal and fixed policies.}
    \label{exmp_infection}
\end{figure}

Since $\hat B=FL=-\varepsilon\,\mathrm{diag}(\beta_1,\beta_2)$, Theorem~\ref{thm_finite} gives $u_i=-\mathrm{sign}(\alpha_i(t))E_{ii}x_i$ with $\alpha_i(t)=C_{\text{iso}}-\varepsilon\beta_ip_i(t)$, where $p_i(t)$ is the expected cost until $T$ of one additional colonized patient in unit $i$. Isolating one patient for one day costs $C_{\text{iso}}$ and prevents on average $\varepsilon\beta_i$ new colonized patients, each with cost $p_i(t)$. Hence, all detected patients in unit $i$ are isolated when $\varepsilon\beta_ip_i(t)>C_{\text{iso}}$, and none otherwise. At $t=0$, $p(0)=(1846,1159)$ USD. In the ICUs, one day of isolation saves on average $\varepsilon\beta_1p_1(0)=0.13\cdot1846=246$ USD, much more than $C_{\text{iso}}=48.4$ USD, while in the wards, where transmission is lower, it saves only $0.044\cdot1159=51$ USD. As $t$ approaches $T$, fewer days remain for an additional colonized patient, and for the patients it colonizes, to develop infections, so $p_i(t)$ decreases to $p_i(T)=0$. Isolation therefore stops when $\varepsilon\beta_ip_i(t)$ falls below $C_{\text{iso}}$, which happens at day 62 in the wards and at day 87 in the ICUs. The expected cost of the optimal policy is $J(0,x_0)=p(0)^\top x_0+c(0)=602$k USD, of which $p(0)^\top x_0=88$k USD is due to the patients colonized at $t=0$ and $c(0)=514$k USD to those admitted later. Isolating all detected patients only in the ICUs, in both units, or in neither costs $612$k, $618$k and $682$k USD, respectively. Fig.~\ref{exmp_infection} shows averages over 1000 simulations, in which the average costs agree with these expected costs.

The model extends directly to a network of hospitals, in which colonized patients are also transferred between hospitals~\cite[]{donker2010patient}. Each hospital adds two states and four event types, and the transfers add nonnegative off-diagonal entries to $A$, so Assumption~\ref{ass_1} still holds and the number of unknowns in~\eqref{ODE_jump} grows linearly with the number of hospitals.

\section{Conclusions}
This work presents a stochastic framework for the $L_1$ optimal control of positive systems driven by jump diffusions and subject to elementwise linear input constraints. In the presented formulation, each jump corresponds to a random event that increases the state by a nonnegative amount, and events occur at a rate that is affine in the state and the input, so that the controller acts on how often events happen. Under these conditions, we show that the positive orthant is forward invariant for  every admissible input, and both the finite-horizon and the long-run average infinite-horizon problems admit explicit solutions. Unlike multiplicative Brownian noise, events whose rates depend on the state and the input affect the optimal solution. However, only their average effect matters, since the value function and the optimal policy depend only on the average increase of the state that the events cause per unit time, and not on the random times at which they occur or the distributions of their sizes. Future work includes considering events that decrease the state, such as departures of individuals in population models, and events whose size and rate both depend on the state, for which the value function is no longer affine. Other directions are the control of stochastic reaction networks, where reactions occur at rates that depend on the number of molecules, and applications to epidemiological networks. 

\bibliographystyle{elsarticle-num}
\bibliography{bibliography}

@book{oskendal,
  title={Stochastic differential equations.},
  author={B. Øksendal},
  year={2003},
  publisher={Springer}
}

@book{PicardLind,
  title={The Theory of Differential
    Equations: Classical and Qualitative.},
  author={W. G. Kelley and A. C. Peterson},
  year={2010},
  publisher={Springer, Science and Business Media}
}

@book{viscosity_fleming,
  title={Controlled {M}arkov Processes and Viscosity Solutions.},
  author={W. H. Fleming and H. M. Soner},
  year={2006},
  publisher={Springer, New York}
}

@article{Luenberger,
  title={Introduction to dynamical systems.},
  author={Luenberger, D.G.},
  journal={J. Wiley and Sons Inc.},
  year={1979}
}

@article{FarinaRinaldi2000,
  author=" L. Farina and S. Rinaldi",
  title="Positive Linear Systems: Theory and Applications",
  journal="Wiley",
  year="2000"
}

@article{kalman_lqg,
  author="R. Kalman",
  title="A New Approach to Linear Filtering and Prediction Problems.",
  journal=" ASME Journal of Basic Engineering",
  year="1960",
  volume="82",
  pages="35-45"
}

@article{stochastic_LR,
  author={A. Gurpegui and T. Tanaka and A. Rantzer},
  journal={IEEE Control Systems Letters}, 
  title={{$L_1$} Optimal Control of Continuous-Time Stochastic Positive Systems}, 
  year={2026},
  volume={10},
  number={},
  pages={1573-1578}}

@book{book_jump_diff,
  title={Applied stochastic processes and control for jump-diffusions: modeling, analysis and computation},
  author={Hanson, Floyd B},
  year={2007},
  publisher={SIAM}
}

@book{book_oskendal_jumps,
  title={Applied stochastic control of jump diffusions},
  author={B. {\O}ksendal and A. Sulem},
  year={2019},
  publisher={Springer}
}

@article{bremaud_martingale,
  title={Point processes and queues},
  author={Br{\'e}maud, Pierre},
  journal={Springer},
  year={1981}
}

@book{khalil,
  title={Nonlinear systems},
  author={Khalil, Hassan K},
  year={2002},
  publisher={Prentice hall}
}

@article{robin1983long,
  title={Long-term average cost control problems for continuous time {M}arkov processes: a survey},
  author={Robin, Maurice},
  journal={Acta Applicandae Mathematica},
  volume={1},
  number={3},
  pages={281--299},
  year={1983},
  publisher={Springer}
}

@book{smith_monotone,
    title={Monotone Dynamical Systems},
    author={H. Smith},
    journal={Mathematical Surveys and Monographs},
    year={1995},
    volume={41},
    publisher={American Mathematical Society}
}

@article{pelupessy2002assess,
  title={How to assess the relative importance of different colonization routes of pathogens within hospital settings},
  author={Pelupessy, Inti and Bonten, Marc JM and Diekmann, Odo},
  journal={Proceedings of the National Academy of Sciences},
  volume={99},
  number={8},
  pages={5601--5605},
  year={2002},
  publisher={National Academy of Sciences}
}

@article{bootsma2006,
  title={Controlling methicillin-resistant {S}taphylococcus aureus: quantifying the effects of interventions and rapid diagnostic testing},
  author={Bootsma, MCJ and Diekmann, Odo and Bonten, Marc JM},
  journal={Proceedings of the National Academy of Sciences},
  volume={103},
  number={14},
  pages={5620--5625},
  year={2006},
  publisher={National Academy of Sciences}
}

@article{hubben2011,
  title={Modelling the costs and effects of selective and universal hospital admission screening for methicillin-resistant {S}taphylococcus aureus},
  author={Hubben, Gijs and Bootsma, Martin and Luteijn, Michiel and Glynn, Diarmuid and Bishai, David and Bonten, Marc and Postma, Maarten},
  journal={PloS one},
  volume={6},
  number={3},
  pages={e14783},
  year={2011},
  publisher={Public Library of Science, San Francisco, USA}
}

@article{mcbryde2007,
  title={A stochastic mathematical model of methicillin resistant {S}taphylococcus aureus transmission in an intensive care unit: predicting the impact of interventions},
  author={McBryde, ES and Pettitt, AN and McElwain, DLS},
  journal={Journal of theoretical biology},
  volume={245},
  number={3},
  pages={470--481},
  year={2007},
  publisher={Elsevier}
}

@article{palau2017continuous,
  title={Continuous state branching processes in random environment: The {B}rownian case},
  author={Palau, Sandra and Pardo, Juan Carlos},
  journal={Stochastic Processes and their Applications},
  volume={127},
  number={3},
  pages={957--994},
  year={2017},
  doi={10.1016/j.spa.2016.07.006}
}

@article{evans2013stochastic,
  title={Stochastic population growth in spatially heterogeneous
         environments},
  author={Evans, Steven N. and Ralph, Peter L. and
          Schreiber, Sebastian J. and Sen, Arnab},
  journal={Journal of Mathematical Biology},
  volume={66},
  number={3},
  pages={423--476},
  year={2013},
  doi={10.1007/s00285-012-0514-0}
}

@article{engen2007stochastic,
  title={Stochastic growth and extinction in a spatial geometric {B}rownian population model with migration and correlated noise},
  author={Engen, Steinar},
  journal={Mathematical Biosciences},
  volume={209},
  number={1},
  pages={240--255},
  year={2007},
  doi={10.1016/j.mbs.2006.08.011}
}

@article{engen2017spatial,
  title={Spatial synchrony and harvesting in fluctuating populations:
         Relaxing the small noise assumption},
  author={Engen, Steinar},
  journal={Theoretical Population Biology},
  volume={116},
  pages={18--26},
  year={2017},
  doi={10.1016/j.tpb.2017.06.002}
}

@article{hening2020harvesting,
  title={Harvesting and seeding of stochastic populations:
         Analysis and numerical approximation},
  author={Hening, Alexandru and Tran, Ky Quan},
  journal={Journal of Mathematical Biology},
  volume={81},
  number={1},
  pages={65--112},
  year={2020},
  doi={10.1007/s00285-020-01502-0}
}

@article{hening2019optimal,
  title={Asymptotic harvesting of populations in random environments},
  author={Hening, Alexandru and Nguyen, Dang H. and
          Ungureanu, Sergiu C. and Wong, Tak Kwong},
  journal={Journal of Mathematical Biology},
  volume={78},
  number={1--2},
  pages={293--329},
  year={2019},
  doi={10.1007/s00285-018-1275-1}
}

@article{ranke2021spatial,
  title={Spatial structure and dispersal dynamics in a house
         sparrow metapopulation},
  author={Ranke, Peter S. and Araya-Ajoy, Yimen G. and
          Ringsby, Thor Harald and P{\"a}rn, Henrik and
          R{\o}nning, Bernt and Jensen, Henrik and
          Wright, Jonathan and S{\ae}ther, Bernt-Erik},
  journal={Journal of Animal Ecology},
  volume={90},
  number={12},
  pages={2767--2781},
  year={2021},
  doi={10.1111/1365-2656.13580}
}

@book{aastrom2012introduction,
  title={Introduction to stochastic control theory},
  author={{\AA}str{\"o}m, Karl J},
  year={2012},
  publisher={Courier Corporation}
}

@article{black1973pricing,
  title={The pricing of options and corporate liabilities},
  author={Black, Fischer and Scholes, Myron},
  journal={Journal of political economy},
  volume={81},
  number={3},
  pages={637--654},
  year={1973},
  publisher={The University of Chicago Press}
}

@book{lande2003stochastic,
  title={Stochastic population dynamics in ecology and conservation},
  author={Lande, Russell and Engen, Steinar and Saether, Bernt-Erik},
  year={2003},
  publisher={OUP Oxford}
}

@article{merton1976option,
  title={Option pricing when underlying stock returns are discontinuous},
  author={Merton, Robert C},
  journal={Journal of financial economics},
  volume={3},
  number={1-2},
  pages={125--144},
  year={1976},
  publisher={Elsevier}
}

@book{cont2003financial,
  title={Financial modelling with jump processes},
  author={Cont, Rama and Tankov, Peter},
  year={2003},
  publisher={CRC press}
}

@article{duffie2000transform,
  title={Transform analysis and asset pricing for affine jump-diffusions},
  author={Duffie, Darrell and Pan, Jun and Singleton, Kenneth},
  journal={Econometrica},
  volume={68},
  number={6},
  pages={1343--1376},
  year={2000},
  publisher={Wiley Online Library}
}

@techreport{duffie2002affine,
  title={Affine processes and application in finance},
  author={Duffie, Darrell and Filipovic, Damir and Schachermayer, Walter},
  year={2002},
  institution={National Bureau of Economic Research}
}

@article{gillespie1977exact,
  title={Exact stochastic simulation of coupled chemical reactions},
  author={Gillespie, Daniel T},
  journal={The journal of physical chemistry},
  volume={81},
  number={25},
  pages={2340--2361},
  year={1977},
  publisher={ACS Publications}
}

@book{anderson2015stochastic,
  title={Stochastic analysis of biochemical systems},
  author={Anderson, David F and Kurtz, Thomas G},
  year={2015},
  publisher={Springer}
}

@article{tang1994necessary,
  title={Necessary conditions for optimal control of stochastic systems with random jumps},
  author={Tang, Shanjian and Li, Xunjing},
  journal={SIAM Journal on control and optimization},
  volume={32},
  number={5},
  pages={1447--1475},
  year={1994},
  publisher={SIAM}
}

@article{framstad2004sufficient,
  title={Sufficient stochastic maximum principle for the optimal control of jump diffusions and applications to finance},
  author={Framstad, Nils C and {\O}ksendal, Bernt and Sulem, Agnes},
  journal={Journal of optimization theory and applications},
  volume={121},
  number={1},
  pages={77--98},
  year={2004},
  publisher={Springer}
}

@article{hu2008partial,
  title={Partial information linear quadratic control for jump diffusions},
  author={Hu, Yaozhong and Øksendal, Bernt},
  journal={SIAM Journal on Control and Optimization},
  volume={47},
  number={4},
  pages={1744--1761},
  year={2008},
  publisher={SIAM}
}

@inproceedings{briat2022continuous1,
  title={Continuous-time and sampled-data optimal control of linear stochastic reaction networks},
  author={Briat, Corentin and Khammash, Mustafa},
  booktitle={2022 IEEE 61st Conference on Decision and Control (CDC)},
  pages={3865--3870},
  year={2022},
  organization={IEEE}
}

@inproceedings{briat2022continuous2,
  title={Continuous and sampled-data {$H_{\infty}$} control of linear stochastic reaction networks},
  author={Briat, Corentin and Khammash, Mustafa},
  booktitle={2022 IEEE 61st Conference on Decision and Control (CDC)},
  pages={1924--1929},
  year={2022},
  organization={IEEE}
}

@article{boel1977optimal,
  title={Optimal control of jump processes},
  author={Boel, R and Varaiya, P},
  journal={SIAM Journal on Control and Optimization},
  volume={15},
  number={1},
  pages={92--119},
  year={1977},
  publisher={SIAM}
}

@article{nagahara2023sparse,
  title={Sparse control for continuous-time systems},
  author={Nagahara, Masaaki},
  journal={International Journal of Robust and Nonlinear Control},
  volume={33},
  number={1},
  pages={6--22},
  year={2023},
  publisher={Wiley Online Library}
}

@incollection{ross2006space,
  title={Space trajectory optimization and {$L_1$}-optimal control problems},
  author={Ross, I Michael},
  booktitle={Elsevier Astrodynamics Series},
  volume={1},
  pages={155--188, V--VIII},
  year={2006},
  publisher={Elsevier}
}

@inproceedings{nagahara2013maximum,
  title={Maximum hands-off control and {$L_1$} optimality},
  author={Nagahara, Masaaki and Quevedo, Daniel E and Ne{\v{s}}i{\'c}, Dragan},
  booktitle={52nd IEEE conference on decision and control},
  pages={3825--3830},
  year={2013},
  organization={IEEE}
}

@article{li2024exact,
  title={Exact dynamic programming for positive systems with linear optimal cost},
  author={Li, Yuchao and Rantzer, Anders},
  journal={IEEE Transactions on Automatic Control},
  volume={69},
  number={12},
  pages={8738--8750},
  year={2024},
  publisher={IEEE}
}

@article{TAC_LR,
   author={A. Gurpegui and M. Jeeninga and E. Tegling and A. Rantzer},
  journal={IEEE Transactions on Automatic Control}, 
  title={Minimax Linear Regulator Problems for Positive Systems}, 
  year={2026},
  volume={71},
  number={8},
  pages={5290-5303}
  }

@article{zhang2014stochastic,
  title={Stochastic stability and stabilization of positive systems with {M}arkovian jump parameters},
  author={Zhang, Junfeng and Han, Zhengzhi and Zhu, Fubo},
  journal={Nonlinear Analysis: Hybrid Systems},
  volume={12},
  pages={147--155},
  year={2014},
  publisher={Elsevier}
}

@article{zong2020,
  title={{$L_1$} Control of Positive Semi-{M}arkov Jump Systems With State Delay},
  author={Zong, Guangdeng and Qi, Wenhai and Karimi, Hamid Reza},
  journal={IEEE Transactions on Systems, Man, and Cybernetics: Systems},
  volume={51},
  number={12},
  pages={7569--7578},
  year={2020},
  publisher={IEEE}
}

@article{qi2018mathscr,
  title={{$L_{\infty}$} Control for Positive Delay Systems With Semi-{M}arkov Process and Application to a Communication Network Model},
  author={Qi, Wenhai and Zong, Guangdeng and Karimi, Hamid Reza},
  journal={IEEE Transactions on Industrial Electronics},
  volume={66},
  number={3},
  pages={2081--2091},
  year={2018},
  publisher={IEEE}
}

@article{donker2010patient,
  title={Patient referral patterns and the spread of hospital-acquired infections through national health care networks},
  author={Donker, Tjibbe and Wallinga, Jacco and Grundmann, Hajo},
  journal={PLoS computational biology},
  volume={6},
  number={3},
  pages={e1000715},
  year={2010},
  publisher={Public Library of Science, San Francisco, USA}
}
\appendix
\section{Positivity-Preserving Simulation}\label{app_sim}
Standard discretizations such as the Euler--Maruyama method may leave the positive orthant even though the solution of~\eqref{sys_dyn} does not~\cite[Ex.~2]{stochastic_LR}. Algorithm~\ref{alg_sim} extends the positivity-preserving scheme of~\cite[Alg.~1]{stochastic_LR} to~\eqref{sys_dyn}. In each step of length $h$, the input is written as $u=-Kx$ with $|K|\le E$, as in the proof of Theorem~\ref{thm_pos}, and the diffusion is propagated with $K$ fixed through the transformation $y_i=x_ie^{-f_i(v_i(t)-v_i(t_\ell))}$ of~\cite[Thm.~2]{stochastic_LR}, where $f_i=\big(\sum_kD_{k,ii}^2\big)^{1/2}$ and $v_i=\sum_k\int(D_{k,ii}/f_i)\,dw_k$ if $f_i>0$. The events of each type are then drawn from a Poisson distribution with the rate evaluated at the beginning of the step, and the state jumps according to~\eqref{state_jump}.

\begin{algorithm}[h]
\caption{Positivity-preserving simulation of~\eqref{sys_dyn}}\label{alg_sim}
\begin{algorithmic}[1]
\Require $T>0$, $N_t\in\mathds N$, $x_0\in\mathds R^n_+$, $A$, $B$, $D_k$ ($k=1,\dots,n_w$), $F$, $\mu$, $M$, $L$, $E$, and a policy $u(t,x)$ with $|u(t,x)|\le Ex$
\State $h\gets T/N_t$, $t_\ell\gets\ell h$
\State $f_i\gets\big(\sum_{k=1}^{n_w}D_{k,ii}^2\big)^{1/2}$ for $i=1,\dots,n$
\For{$\ell=0,\dots,N_t-1$}
    \State $u_\ell\gets u(t_\ell,x_\ell)$
    \State $\sigma_{\ell,j}\gets -u_{\ell,j}/(E_jx_\ell)$ if $E_jx_\ell>0$ and $\sigma_{\ell,j}\gets0$ otherwise, for $j=1,\dots,m$
    \State $K_\ell\gets\mathrm{diag}(\sigma_\ell)E$
    \State Sample $\xi_k\sim\mathcal N(0,1)$ and set $\Delta w_k\gets\sqrt h\,\xi_k$ for $k=1,\dots,n_w$
    \State $\Delta v_i\gets\sum_{k=1}^{n_w}(D_{k,ii}/f_i)\Delta w_k$ if $f_i>0$ and $\Delta v_i\gets0$ otherwise, for $i=1,\dots,n$
    \State $x_\ell^-\gets\mathrm{diag}\big(e^{f_1\Delta v_1},\dots,e^{f_n\Delta v_n}\big)\exp\!\big((A-BK_\ell-\tfrac12\mathrm{diag}(f_1^2,\dots,f_n^2))h\big)\,x_\ell$
    \State Sample $\Delta P_j\sim\mathrm{Poisson}\big(\lambda_j(x_\ell,u_\ell)h\big)$ for $j=1,\dots,n_p$
    \State $x_{\ell+1}\gets x_\ell^-+\sum_{j=1}^{n_p}F_j\Delta P_j$
\EndFor
\Ensure $\{x_\ell\}_{\ell=0}^{N_t}$
\end{algorithmic}
\end{algorithm}

\begin{prop}\label{prop_sim}
Let Assumption~\ref{ass_1} hold and $x_0\in\mathds R^n_+$. Then the iterates of Algorithm~\ref{alg_sim} satisfy $x_\ell\in\mathds R^n_+$ for $\ell=0,\dots,N_t$ and every realization of $\xi_k$ and $\Delta P_j$.
\end{prop}
\begin{proof}
Assume $x_\ell\ge0$. If $E_jx_\ell>0$, then $|\sigma_{\ell,j}|\le1$ by $|u_\ell|\le Ex_\ell$, and $-\sigma_{\ell,j}E_jx_\ell=u_{\ell,j}$. If $E_jx_\ell=0$, then $|u_{\ell,j}|\le E_jx_\ell=0$, so $u_{\ell,j}=0=-\sigma_{\ell,j}E_jx_\ell$. Hence $u_\ell=-K_\ell x_\ell$ and, since $E\ge0$, $|K_\ell|=\mathrm{diag}(|\sigma_\ell|)E\le E$. Therefore $|BK_\ell|\le|B|E$, so the off-diagonal entries of $A-BK_\ell-\tfrac12\mathrm{diag}(f_1^2,\dots,f_n^2)$ are bounded below by those of $A-|B|E$, which are nonnegative by $(ii)$ in Assumption~\ref{ass_1}. The exponential of a Metzler matrix is nonnegative~\cite{FarinaRinaldi2000}, and $e^{f_i\Delta v_i}>0$, so $x_\ell^-\ge0$. By $(iv)$ in Assumption~\ref{ass_1}, $\lambda(x_\ell,u_\ell)\ge0$, so $\Delta P_j$ is well defined, and by $(iii)$, $x_{\ell+1}=x_\ell^-+\sum_jF_j\Delta P_j\ge0$. Since $x_0\ge0$, the claim follows by induction.
\end{proof}
Proposition~\ref{prop_sim} holds for every step size and every policy with $|u|\le Ex$, including nonlinear policies and a non-diagonal $E$. When many sample paths are simulated under a policy whose gain depends only on time, such as~\eqref{K(t)} or~\eqref{K_avg} with $\sigma_j=0$ whenever $(r+\hat B^\top p)_j=0$, the matrix exponential in line~9 is the same for all paths and needs to be computed only once per step.
\end{document}